\documentclass[letterpaper,twoside]{article}
\usepackage[margin=1.05in,headheight=14pt]{geometry}
\usepackage{amsmath,amssymb}
\usepackage{amsthm}
\newtheorem{theorem}{Theorem}[section]
\newtheorem{corollary}[theorem]{Corollary}
\newtheorem{lemma}[theorem]{Lemma}
\newtheorem{proposition}[theorem]{Proposition}
\usepackage{fancyhdr}
\usepackage{tikz}
\usetikzlibrary{arrows.meta,decorations.markings}
\usepackage{float,needspace}
\usepackage{caption}
\numberwithin{equation}{section}

\newcommand{\papertitle}{On the Bourgain--Spencer conjecture for annealed Green's functions}
\title{\papertitle}
\author{Max Bhagwati and Marius Lemm}
\date{}

\fancypagestyle{plain}{%
  \fancyhf{}
  \fancyfoot[C]{\normalfont\scriptsize\thepage}
}

\tikzset{
  shell boundary/.style={draw=black,line width=.28pt},
  shell rim/.style={draw=black,line width=.58pt},
  shell jump/.style={draw=black,line width=.9pt,shorten >=1.3pt,-{Stealth[length=2.2mm]}},
  shell vertex/.style={circle,fill=black,inner sep=1.3pt,outer sep=0pt},
  shell label/.style={inner sep=.8pt},
}

\newcommand{\ShellGeometry}[1][h]{%
  \fill[black!11] (124:3.15)
    arc[start angle=124,end angle=-17,radius=3.15] -- (-17:3.5)
    arc[start angle=-17,end angle=124,radius=3.5] -- cycle;
  \foreach \radius in {2.1,2.45,2.8,3.85,4.2}
    \draw[shell boundary] (124:\radius) arc[start angle=124,end angle=-17,radius=\radius];
  \foreach \radius in {3.15,3.5}
    \draw[shell rim] (124:\radius) arc[start angle=124,end angle=-17,radius=\radius];
  \begin{scope}[shift={(214:.30)}]
    \draw[shell rim,{Bar[width=4pt]}-{Bar[width=4pt]}]
      (124:3.15) -- node[left=6pt] {$\dfrac{r}{8n}$} (124:3.5);
  \end{scope}
  \node[anchor=north] at (2.05,-.78) {$S_1$};
  \node[anchor=north] at (3.055,-1.087) {$S_{#1}$};
  \node[anchor=north] at (3.755,-1.299) {$S_n$};
  \coordinate (x0) at (0,0);
  \coordinate (xn) at (8.4,4.05);
  \begin{scope}[shift={(-.27,.30)}]
    \coordinate (x0t) at (0,0);
    \coordinate (xnt) at (8.4,4.05);
  \end{scope}
  \coordinate (a1)  at (1.50,1.12);
  \coordinate (b1)  at (52:4.025);
  \coordinate (a2)  at (-.20,4.76);
  \coordinate (b2)  at (-.46,2.93);
  \coordinate (b2label) at (.04,2.99);
  \coordinate (returncontrol) at (-.56,3.40);
  \coordinate (a3)  at (1.00,-.80);
  \coordinate (b3)  at (5.35,.58);
  \draw[black,dashed,line width=.35pt] (82:.48)
    arc[start angle=82,end angle=405,radius=.48];
  \draw[black,dashed,line width=.35pt] (8.4,4.05) ++(147:.48) arc[start angle=147,end angle=470,radius=.48];
}

\newcommand{\ShellCrossings}{%
  \draw[shell jump] (a1) to[bend right=14] (b1);
  \draw[shell jump] (a2) .. controls (-.95,4.08) and (returncontrol) .. (b2);
  \draw[shell jump] (a3) .. controls (2.45,-.86) and (4.12,-.20) .. (b3);
  \foreach \p in {x0,x0t,xn,xnt,a1,b1,a2,b2,a3,b3}
    \node[shell vertex] at (\p) {};
}

\newcommand{\ShellAnnotations}{%
  \node[shell label] at (-.10,-.22) {$x_0$};
  \node[shell label,above=7pt] at (x0t) {$x_0^\tau$};
  \node[shell label] at (8.41,3.35) {$x_n$};
  \node[shell label,above=7pt] at (xnt) {$x_n^\tau$};
  \node[shell label,anchor=east] at (1.42,1.37) {$x_{j_1-1}$};
  \node[shell label,anchor=west] at (2.88,3.20) {$x_{j_1}$};
  \node[shell label] at (-.21,5.03) {$x_{j_2-1}$};
  \node[shell label] at (b2label) {$x_{j_2}$};
  \node[shell label] at (1.03,-1.12) {$x_{j_3-1}$};
  \node[shell label,anchor=west] at (5.50,.49) {$x_{j_3}$};
}

\newcommand{\BlockTrail}[2]{\draw[block path,direction=#1] #2;}

\newcommand{\ShellPathPicture}[1]{%
  \begin{tikzpicture}[
    x=1.1cm,y=1.1cm,every node/.style={font=\small},
    block path/.style={draw=black,line width=.83pt,line cap=round,
      dash pattern=on 0pt off 2.45pt},
    direction/.style={postaction={decorate},decoration={markings,
      mark=at position ##1 with {\arrow{Stealth[length=1.55mm,width=1mm]}}}},
    block name/.style={inner sep=1pt},
    visit/.style={circle,draw=black,fill=white,line width=.8pt,
      inner sep=0pt,minimum size=4.1pt},
    extra step/.style={shell jump}
  ]
    \path[use as bounding box] (-3.05,-2.04) rectangle (9.69,5.18);
    \ifnum#1=0\relax
      \ShellGeometry[h]
    \else
      \ShellGeometry
    \fi
    \coordinate (z) at (1.02,.68);
    \coordinate (w) at (5.25,3.58);

    \draw[block path,postaction={decorate},decoration={markings,
      mark=at position .44 with {\arrow{Stealth[length=1.55mm,width=1mm]}},
      mark=at position .85 with {\arrow{Stealth[length=1.55mm,width=1mm]}}}]
      (x0t) .. controls (.12,.33) and (.78,.46) .. (z) -- (a1);

    \ifnum#1=0
      \coordinate (outU) at (-1.08,2.31);
      \coordinate (outV) at (-1.36,3.47);
      \coordinate (backV) at (-1.95,3.18);
      \coordinate (backU) at (-1.16,1.93);
      \BlockTrail{.50}{(b2) .. controls (-.72,2.91) and (-1.02,2.70) .. (outU)}
      \draw[extra step] (outU) to[bend right=16] (outV);
      \BlockTrail{.55}{(outV) .. controls (-1.60,3.46) and (-1.79,3.36) .. (backV)}
      \draw[extra step] (backV) to[bend right=16] (backU);
      \BlockTrail{.46}{(backU) .. controls (-1.05,1.55) and (-1.15,1.12) .. (-1.01,.55)
        .. controls (-.80,-.55) and (-.34,-.85) .. (.13,-.85)
        .. controls (.52,-.85) and (.75,-.77) .. (a3)}
    \else
      \BlockTrail{.47}{(b2) .. controls (-.16,1.88) and (.15,1.58) .. (.32,1.40)
        .. controls (.63,1.08) and (1.02,1.14) .. (z)}
      \ifnum#1=1
        \BlockTrail{.69}{(z) .. controls (1.02,.23) and (.73,-.41) .. (a3)}
      \else
        \coordinate (outU) at (1.69,.09);
        \coordinate (outV) at (4.43,1.72);
        \coordinate (backV) at (4.73,.89);
        \coordinate (backU) at (1.85,-.38);
        \BlockTrail{.72}{(z) .. controls (1.02,.25) and (1.37,.07) .. (outU)}
        \draw[extra step] (outU) to[bend left=12] (outV);
        \ifnum#1=3
          \BlockTrail{.50}{(outV) .. controls (4.59,2.21) and (4.51,3.02) .. (w)}
        \else
          \BlockTrail{.49}{(outV) .. controls (4.63,2.32) and (4.20,3.37) .. (4.63,3.78)
            .. controls (4.83,3.96) and (5.07,3.76) .. (w)}
        \fi
        \ifnum#1=3
          \BlockTrail{.45}{(w) .. controls (5.25,3.01) and (5.49,2.25) .. (5.34,1.71)
            .. controls (5.21,1.36) and (4.99,1.06) .. (backV)}
        \else
          \BlockTrail{.45}{(w) .. controls (4.85,3.08) and (5.62,2.43) .. (5.40,1.73)
            .. controls (5.26,1.39) and (4.99,1.06) .. (backV)}
        \fi
        \draw[extra step] (backV) to[bend left=10] (backU);
        \ifnum#1=4
          \draw[block path,postaction={decorate},decoration={markings,
            mark=at position .22 with {\arrow{Stealth[length=1.55mm,width=1mm]}},
            mark=at position .77 with {\arrow{Stealth[length=1.55mm,width=1mm]}}}]
            (backU) .. controls (2.00,-.08) and (1.51,.41) .. (z);
          \BlockTrail{.69}{(z) .. controls (.55,.38) and (.42,-.36) .. (a3)}
        \else
          \BlockTrail{.64}{(backU) .. controls (1.44,-.40) and (1.19,-.58) .. (a3)}
        \fi
      \fi
    \fi

    \ifodd#1
      \BlockTrail{.53}{(b1) .. controls (3.35,4.03) and (4.73,3.94) .. (w)}
      \BlockTrail{.51}{(w) .. controls (4.38,5.46) and (1.32,5.16) .. (a2)}
    \else
      \BlockTrail{.48}{(b1) .. controls (2.66,4.04) and (1.99,4.63) .. (1.32,4.79)
        .. controls (.83,4.91) and (.22,4.85) .. (a2)}
    \fi

    \ifnum#1=0
      \BlockTrail{.56}{(b3) .. controls (6.29,1.56) and (6.45,3.95) .. (7.46,4.36)
        .. controls (7.80,4.50) and (7.94,4.53) .. (xnt)}
    \else
      \BlockTrail{.45}{(b3) .. controls (6.24,1.37) and (6.28,2.79) .. (w)}
      \BlockTrail{.58}{(w) .. controls (6.16,4.05) and (7.62,4.73) .. (xnt)}
    \fi

    \ifnum#1=1\else
      \foreach \pt in {outU,outV,backV,backU}
        \fill (\pt) circle[radius=1.20pt];
    \fi
    \ShellCrossings
    \ShellAnnotations
    \node[block name] at (.60,.86) {$I_1$};
    \ifnum#1=0
      \node[block name] at (-1.32,.94) {$I_3$};
      \node[block name] at (-2.49,3.39) {$I_3$};
      \node[block name] at (6.66,2.40) {$I_4$};
    \else
      \node[block name] at (.01,1.24) {$I_3$};
      \node[block name] at (6.45,4.48) {$I_4$};
      \node[visit] at (z) {};
      \node[visit] at (w) {};
      \ifnum#1=4
        \node[inner sep=.7pt] at (1.21,1.01) {$z$};
      \else
        \node[inner sep=.7pt,below left=1.5pt,xshift=-.6pt,yshift=-3pt] at (z) {$z$};
      \fi
      \node[inner sep=.7pt,above=2.5pt,xshift=3pt,yshift=4pt] at (w) {$w$};
    \fi
    \ifodd#1
      \node[block name] at (2.87,5.26) {$I_2$};
    \else
      \node[block name] at (1.46,5.06) {$I_2$};
    \fi
    \ifnum#1=3
      \node[block name] at (4.40,2.69) {$I_3$};
    \fi
    \ifnum#1=2
      \node[shell label] at (1.60,.43) {$x_{q-1}$};
      \node[shell label,anchor=west] at (4.56,1.73) {$x_q$};
      \node[block name] at (4.72,4.18) {$I_3$};
    \fi
    \ifnum#1=4
      \node[shell label,anchor=west] at (4.85,.95) {$x_{q-1}$};
      \node[shell label,anchor=east,xshift=-2.7pt] at (backU) {$x_q$};
      \node[block name] at (4.72,4.18) {$I_3$};
    \fi
  \end{tikzpicture}%
}

\begin{document}
\maketitle

\begin{abstract}
We study random divergence-form elliptic operators 
on $\mathbb Z^d$ at small ellipticity contrast $\delta$. The Bourgain--Spencer conjecture states that the convolution kernel
of the effective coefficient operator associated with the annealed
zero-energy Green's function decays with polynomial rate
$-3d+\eta$ for any $\eta>0$. Here, we prove that the decay rate is  in fact $-3d$ and we show this is sharp. Our proof builds on the harmonic analysis ideas pioneered by Bourgain but it exploits much more geometry of the perturbative paths, enabled by the Glauber calculus approach recently introduced by Duerinckx, Pagano, and the second author. 
As an application, we obtain  
approximations of the averaged solution in the homogenization
regime up to order $2d$.
\end{abstract}

\section{Introduction}\label{sec:main}
A general regularity theory of divergence-form elliptic equations was developed by de Giorgi, Nash, and Moser~\cite{DeGiorgi,Nash,Moser}. This theory applies to  all measurable and bounded coefficients, but this also makes it sensitive to counterexamples to regularity results that are expected to be non-generic. The large-scale regularity theory of elliptic equations with random coefficients is known as stochastic homogenization theory and is relevant to the description of random media~\cite{GNO,Kozlov,PapanicolaouVaradhan}. Here, we do not follow the usual techniques of homogenization theory, but instead we use a perturbative approach at small ellipticity contrast pioneered by Bourgain in~\cite{Bourgain}, which is based on controlling a highly oscillatory path expansion. We now introduce the setting and state our main result. We then review the associated literature and connect the result to homogenization theory afterwards.

Fix a dimension $d\ge3$. Let
$\sigma=(\sigma(x,\omega))_{x\in\mathbb Z^d}$ be a family of real-valued i.i.d. random variables on a probability space
$\Omega$, with $|\sigma|\le1$ almost surely.
We henceforth suppress the dependence on $\omega$.
Let $c_d>0$ be sufficiently small. Throughout, subscripts on constants indicate the parameters on which they depend.
For a rescaling factor $0<\varepsilon\le1$, a perturbative factor
$0<\delta<1$ and a deterministic vector field
$f\in\ell^2(\varepsilon\mathbb Z^d)^d$, consider the unique
Lax--Milgram solution
$u_{\varepsilon,f}^\delta\in\dot H^1(\varepsilon\mathbb Z^d)$ of the random equation
\begin{equation*}
 \nabla^*
 \big((1+\delta\sigma(\tfrac{\cdot}{\varepsilon}))
       \nabla u_{\varepsilon,f}^\delta\big)
 =-\nabla^*f.
\end{equation*}
Here, we use the function spaces set up in~\cite[Section~2.1]{KL},
rescaled to $\varepsilon\mathbb Z^d$. 

In the unscaled setting $\varepsilon=1$, we establish the conjectured
endpoint decay of the convolution kernel in the deterministic equation
for the averaged solution $\mathbb E[u_{1,f}^\delta]$.

\begin{theorem}[Main result]\label{thm:main}
There exists $C_d,c_d>0$ such that
for all $\delta\in (0,c_d)$ and all $f\in\ell^2(\mathbb Z^d)^d$, the averaged solution $\mathbb E[u_{1,f}^\delta]$ is the unique Lax--Milgram solution of
\begin{equation*}
 \nabla^*\big(B_0^\delta\nabla\mathbb E[u_{1,f}^\delta]\big)
 =-\nabla^*f.
\end{equation*}
Here $B_0^\delta$ is a self-adjoint, uniformly elliptic convolution operator on
$\ell^2(\mathbb Z^d)^d$, independent of $f$, whose kernel $b_0^\delta$
satisfies
\begin{equation*}
 \big|(b_0^\delta)_{ij}(x)\big|
 \le C_d\delta^4(1+|x|)^{-3d}
 \qquad\text{for }x\in\mathbb Z^d\setminus\{0\}
\end{equation*}
for all $i,j\in\{1,\ldots,d\}$. In particular, its Fourier symbol
$\widehat B_0^\delta$ is of H\"older class
$C^{2d-\eta}(\mathbb T^d)$ for each $0<\eta<1$, where we identify $\mathbb T^d$ with $[-\pi,\pi]^d$.
\end{theorem}

The Fourier-analytic perspective underlying this problem goes back
to the early work of Conlon and Naddaf~\cite{CN-Green,CN-homogenization}
and was later rediscovered in a different form by Sigal~\cite{Sigal}.
Building on Sigal's formulation, Bourgain pioneered the investigation
of this problem~\cite{Bourgain} and introduced novel ideas from harmonic analysis to obtain the exponent $-2d+c_d \delta$. Kim and the second author~\cite{KL} iterated this approach shortly after,
improving the exponent to $-3d+c_d \delta$. This was applied in \cite{KellerLemm} to obtain asymptotics of higher-order Green's function derivatives. The proof of \cite{KL} was extended to continuum and long-ranged systems in \cite{DLP}, which also introduced the use of Malliavin calculus  that also plays a role for us, as we discuss in the proof strategy section \ref{ssect:structure}.

The endpoint exponents $-3d+c_d \delta$ of  \cite{Bourgain,KL,DLP}  depend on the perturbative disorder strength. The \textit{Bourgain-Spencer conjecture} states that one can remove this and obtain decay  $-3d+\eta$ for any $\eta$ \cite{DGL,Duerinckx-BS}. A short exposition can be found in~\cite{DR}. 

Theorem  \ref{thm:main} shows that one can in fact obtain decay $-3d$ exactly without any $\eta$-correction, which is stronger than the Bourgain-Spencer conjecture. 

In Appendix A, we show that the $-3d$ decay is sharp. Therefore,   the asymptotic polynomial decay rate is now known exactly.

\subsection{Applications to quantitative stochastic homogenization theory}
These decay exponents have concrete applications to quantitative stochastic homogenization theory by mapping them to regularity properties of a certain Fourier symbol. Duerinckx, Gloria and the second author~\cite{DGL}
identified these  
implications and emphasized the relevance of the Bourgain-Spencer conjecture in this context. The higher-order corrector theory was further developed in \cite{Duerinckx-BS,LOW}. Recently, Conlon and Dabkowski  \cite{CG} connected it to interpolation techniques.

To draw the corresponding
consequences of Theorem~\ref{thm:main}, we return to the
rescaled setting and consider the homogenization regime
$\varepsilon\downarrow0$. Following~\cite[Proposition~2.1]{DGL}, we expand
$\widehat B_0^\delta(\varepsilon\,\cdot)$ in the Fourier symbols
of the discrete differences and, for $m=1,\ldots,2d$,
recursively define
$\bar u_{\varepsilon,f}^{\delta,m}\in\dot H^1(\varepsilon\mathbb Z^d)$
as the unique Lax--Milgram solution of
\begin{equation}\label{eq:higher-order-recursion}
 \nabla^*\widehat B_0^\delta(0)\nabla
 \bar u_{\varepsilon,f}^{\delta,m}
 =
 -\nabla^*\left(
 f+
 \sum_{k=2}^{m}
 \sum_{|\alpha|=k-1}
 \left(
 \sum_{x\in\mathbb Z^d}
 b_0^\delta(x)\prod_{j=1}^d\binom{-x_j}{\alpha_j}
 \right)
 \nabla^\alpha\nabla
 \bar u_{\varepsilon,f}^{\delta,m+1-k}
 \right).
\end{equation}

Homogenization theory typically studies the fluctuation error $u_{\varepsilon,f}^\delta- \mathbb E[u_{\varepsilon,f}^\delta]$ which is of order $\varepsilon^{d/2}$. It came as a surprise when it was realized in \cite{DGL} that the refinement \cite{KL} of Bourgain's result \cite{Bourgain} allows to approximate the average $\mathbb E[u_{\varepsilon,f}^\delta]$ up to order $2d-C_d\delta$. Our resolution of the Bourgain-Spencer conjecture in Theorem \ref{thm:main}  improves this approximation to $2d$ up to a logarithmic correction.

\begin{corollary}[Application to averages in homogenization theory]\label{cor:higher-order}
There exists $C_d,c_d>0$ such that
for all $\delta\in (0,c_d)$, we have
\begin{equation*}
 \left\|\nabla
 \left(
 \mathbb E[u_{\varepsilon,f}^\delta]
 -\bar u_{\varepsilon,f}^{\delta,2d}
 \right)\right\|_{\ell^2(\varepsilon\mathbb Z^d)}
 \le
 C_d\delta^4\varepsilon^{2d}\log(2/\varepsilon)
 \left\|(I-\varepsilon^{-2}\Delta)^d f\right\|_{\ell^2(\varepsilon\mathbb Z^d)}.
\end{equation*}
\end{corollary}Compared with its conditional continuum
analogue~\cite[Corollary~4.3]{DGL}, the endpoint decay yields
a sharper approximation rate of $\varepsilon^{2d}\log(2/\varepsilon)$
instead of $\varepsilon^{2d-\eta}$, while the boundedness of
the discrete difference operators allows us to require only
$2d$ rather than $4d-1$ derivatives of $f$.
\begin{proof}[Proof of Corollary~\ref{cor:higher-order} assuming Theorem \ref{thm:main}] We follow Step~1 in the proof of~\cite[Proposition~2.1]{DGL}.
By rescaling, the coefficient operator in the equation for
$\mathbb E[u_{\varepsilon,f}^\delta]$ has Fourier symbol
$\widehat B_0^\delta(\varepsilon\xi)$ for
$\xi\in[-\pi/\varepsilon,\pi/\varepsilon]^d$.
In contrast to the continuum setting of~\cite{DGL},
the Taylor expansion is taken in the Fourier multipliers
$\widehat\nabla_j(\xi)=e^{\mathrm i\varepsilon\xi_j}-1$
of the discrete differences.
By the standard binomial Taylor estimate and
Theorem~\ref{thm:main}, we obtain for $\xi\ne0$
\begin{equation*}
\begin{aligned}
 &\left|\widehat B_0^\delta(\varepsilon\xi)
 -\sum_{|\alpha|<2d}
 \left(\sum_{x\in\mathbb Z^d}
 b_0^\delta(x)\prod_{j=1}^d\binom{-x_j}{\alpha_j}\right)
 \widehat\nabla^\alpha(\xi)\right|\\
 &\qquad\le C_d\delta^4
 \left(
 |\widehat\nabla(\xi)|^{2d}
 \sum_{0<|x|\le|\widehat\nabla(\xi)|^{-1}}
 \frac{|x|^{2d}}{(1+|x|)^{3d}}
 +|\widehat\nabla(\xi)|^{2d-1}
 \sum_{|x|>|\widehat\nabla(\xi)|^{-1}}
 \frac{|x|^{2d-1}}{(1+|x|)^{3d}}
 \right)\\
 &\qquad\le C_d\delta^4|\widehat\nabla(\xi)|^{2d}
 \log(2+|\widehat\nabla(\xi)|^{-1}).
\end{aligned}
\end{equation*}

The standard energy estimate for constant-coefficient equations,
applied in Fourier space to the successive differences
of~\eqref{eq:higher-order-recursion}, gives by induction
\begin{equation*}
 \left|\mathcal F\nabla
 \big(\bar u_{\varepsilon,f}^{\delta,j}
 -\bar u_{\varepsilon,f}^{\delta,j-1}\big)\right|
 \le C_d|\widehat\nabla(\xi)|^{j-1}|\widehat f|
 \quad\textnormal{for $j=2,\ldots,2d$.}
\end{equation*}
Together with $|\mathcal F\nabla\bar u_{\varepsilon,f}^{\delta,1}|
\le C_d|\widehat f|$ and $|\widehat\nabla(\xi)|\le2\sqrt d$,
this gives
\begin{equation*}
 |\mathcal F\nabla\bar u_{\varepsilon,f}^{\delta,2d}|
 \le C_d|\widehat f|.
\end{equation*}
Reorganizing~\eqref{eq:higher-order-recursion}
as in~\cite[Equation~(2.6)]{DGL} and using
Theorem~\ref{thm:main} to bound the nonconstant Taylor
coefficients, we apply the energy estimate once more
to obtain
\begin{equation*}
\begin{aligned}
 |\mathcal F\nabla&
 \big(\mathbb E[u_{\varepsilon,f}^\delta]
 -\bar u_{\varepsilon,f}^{\delta,2d}\big)|
 \\&\le C_d\delta^4|\widehat\nabla(\xi)|^{2d}
 \log(2+|\widehat\nabla(\xi)|^{-1})|\widehat f|+C_d\delta^4\sum_{k=2}^{2d}
 |\widehat\nabla(\xi)|^{k-1}
 \left|\mathcal F\nabla
 \big(\bar u_{\varepsilon,f}^{\delta,2d}
 -\bar u_{\varepsilon,f}^{\delta,2d+1-k}\big)\right|\\
 &\le C_d\delta^4|\widehat\nabla(\xi)|^{2d}
 \log(2+|\widehat\nabla(\xi)|^{-1})|\widehat f|.
\end{aligned}
\end{equation*}
Here, unlike in the continuum setting, we have used
the boundedness of the discrete difference symbols.
Since $-\Delta=\nabla^*\nabla$ has symbol
$|\widehat\nabla(\xi)|^2$ and
\begin{equation*}
 |\widehat\nabla(\xi)|^{2d}
 \log(2+|\widehat\nabla(\xi)|^{-1})
 \le C_d\varepsilon^{2d}\log(2/\varepsilon)
 (1+\varepsilon^{-2}|\widehat\nabla(\xi)|^2)^d,
\end{equation*}
the claim follows by Plancherel's theorem.
\end{proof}

\subsection{The perturbative series}
As in Bourgain's approach, the proof of
Theorem~\ref{thm:main} is reduced to the estimate in Proposition~\ref{prop:path-endpoint}.

We refer to~\cite[Section~2]{KL} for the underlying operator
theory and to~\cite[Section~2]{Bourgain}
and~\cite[Section~1.2.1]{KL} for the derivation of the
perturbation series. Let $P=\mathbb E[\cdot]$ denote the orthogonal projection acting
on $L^2(\mathbb Z^d\times\Omega)$, and set $P^\perp=I-P$.
Introduce the matrix $K=\nabla(-\Delta)^{-1}\nabla^*$ with
convolution singular integral operators
$K_{ij}=\nabla_i(-\Delta)^{-1}\nabla_j^*$ as entries.
Their real kernels $K_{ij}(x,y)$ satisfy the symmetry
$K_{ij}(x,y)=K_{ji}(y,x)$ and the decay bound
\begin{equation}\label{eq:kernel-decay}
 |K_{ij}(x,y)|\le C_d(1+|x-y|)^{-d}.
\end{equation}
The operators satisfy the norm bounds
\begin{equation}\label{eq:kernel-lp}
 \|K_{ij}\|_{\ell^2\to\ell^2}\le1
 \quad\textnormal{and}\quad
 \|K_{ij}\|_{\ell^p\to\ell^p}\le C_{d,p}
 \quad\textnormal{for }1<p<\infty.
\end{equation}
The Feshbach--Schur formula, as used by Sigal~\cite{Sigal},
gives the following perturbation series for the operator $B_0^\delta$
in Theorem~\ref{thm:main}:
\begin{equation}\label{eq:effective-series}
 B_0^\delta=(1+\delta\mathbb E[\sigma(0)])I
 +\delta\sum_{n=1}^\infty(-\delta)^n
 P\sigma(KP^\perp\sigma)^nP.
\end{equation}

As in~\cite[Section~3.1]{KL}, we represent the kernels of the individual
terms in~\eqref{eq:effective-series} as sums over paths between the endpoints.
For $n\ge1$ and $i_0,\ldots,i_n\in\{1,\ldots,d\}$,
write $K_a=K_{i_{a-1}i_a}$ for $a=1,\ldots,n$.
For each set of paths $X\subseteq(\mathbb Z^d)^{n-1}$, define
the absolutely convergent path sum
\begin{equation*}
 f_X(x_0,x_n)=
 \sum_{(x_1,\ldots,x_{n-1})\in X}
 \big(P\sigma(x_0)P^\perp\sigma(x_1)\ldots P^\perp\sigma(x_n)\big)
K_1(x_{0},x_1)\ldots K_n(x_{n-1},x_n).
\end{equation*}
Expanding the matrix products in~\eqref{eq:effective-series}
with $i_0=i$ and $i_n=j$, we obtain for $x\ne y$
\begin{equation*}
 (b_0^\delta)_{ij}(x-y)
 =\delta\sum_{n=1}^\infty(-\delta)^n
 \sum_{i_1,\ldots,i_{n-1}=1}^d
 f_{(\mathbb Z^d)^{n-1}}(x,y).
\end{equation*}

Our main task is to estimate
the individual terms of this series.
We make this precise in the following reduction,
based on~\cite[Proposition~3.2]{KL}.

\begin{proposition}\label{prop:path-endpoint}
If there exists $C_d>0$ such that the estimate
\begin{equation}\label{eq:path-endpoint}
 |f_{(\mathbb Z^d)^{n-1}}(x_0,x_n)|
 \le C_d^n(1+r)^{-3d}
\end{equation}
holds for all $n\ge3$, all indices $i_0,\ldots,i_n\in\{1,\ldots,d\}$
and all endpoints $x_0,x_n\in\mathbb Z^d$ with $r=|x_n-x_0|>C_dn^2$,
then Theorem~\ref{thm:main} holds.
\end{proposition}

\begin{proof}
Using~\eqref{eq:kernel-lp}, $|\sigma|\le1$ and the
$L^2(\Omega)$ contraction of $P^\perp$, we obtain
\begin{equation*}
 |f_{(\mathbb Z^d)^{n-1}}(x_0,x_n)|
 \le\|P\sigma K_1P^\perp\sigma\ldots
 K_nP^\perp\sigma\|_{L^2\to L^2}
 \le1,
\end{equation*}
so~\eqref{eq:path-endpoint} also holds for $0<r\le C_dn^2$,
since $(1+r)^{3d}\le C_d^n$ in this range. One observes that by reducibility
$f_{(\mathbb Z^d)^{n-1}}(x,y)=0$ for $n=1,2$ and $x\ne y$.
Hence, by~\eqref{eq:path-endpoint},
\begin{equation*}
 |(b_0^\delta)_{ij}(x-y)|
 \le\delta\sum_{n=3}^\infty
 \delta^n d^{n-1}C_d^n(1+|x-y|)^{-3d}
 \le C_d\delta^4(1+|x-y|)^{-3d}.
\end{equation*}The claimed H\"older regularity of $\widehat B_0^\delta$
then follows from this decay estimate by standard Fourier series arguments.
\end{proof}

From now on, fix $n\ge3$, the indices $i_0,\ldots,i_n$
and the endpoints $x_0,x_n$ with $r>C_dn^2$,
where $C_d$ is sufficiently large.
The remaining task is to prove~\eqref{eq:path-endpoint}.

\subsection{Structure of the Proof}\label{ssect:structure}
Compared with Bourgain's approach, our proof of~\eqref{eq:path-endpoint} ties the geometry
and the probabilistic cancellations of the paths between
the endpoints more closely together. 

Bourgain uses independence to discard certain reducible paths from the sum,
and his ingenious disjointification lemma is tailored to the combinatorics
of the overlapping path classes left by this reduction, allowing his
deterministic lemma to control the reduced sum afterwards.
In~\cite{DLP}, the Malliavin expansion distinguishes the contributions
to the path sum through the couplings it generates, bypassing both
the reduction and the subsequent disjointification.

Our reduction does not produce these combinatorics.
Instead, to reorganize the resulting sum in Section~\ref{sec:expansion} and set the stage for the
deterministic estimates in Section~\ref{sec:deterministic}, we follow the
suggestion in~\cite[footnote~1]{DLP} and use Glauber calculus, the discrete
counterpart of Malliavin calculus, as in~\cite{Duerinckx}.
Our strategy suggests a possible route to the Gaussian continuum
case of~\cite[Conjecture~1.3]{DGL}.

The deterministic estimates we employ are similar in flavour to Bourgain's in that
they make use of the Calder\'on--Zygmund theory of the kernels. When discarding paths from the sum, the delicate point is to retain enough structure to exploit the cancellations of the kernels
through operator norm bounds. In Bourgain's deterministic lemma, one singles out a long
step on the scale of $r$, which contributes a factor of decay
$r^{-d}$, and controls the remaining path segments by operator
norm bounds. Summing over the free start and landing points
of the long step using H\"older's inequality with exponents
depending on $\eta$ incurs both a volume factor $r^\eta$
and an operator norm factor $\eta^{1-n}$.

\begin{figure}[H]
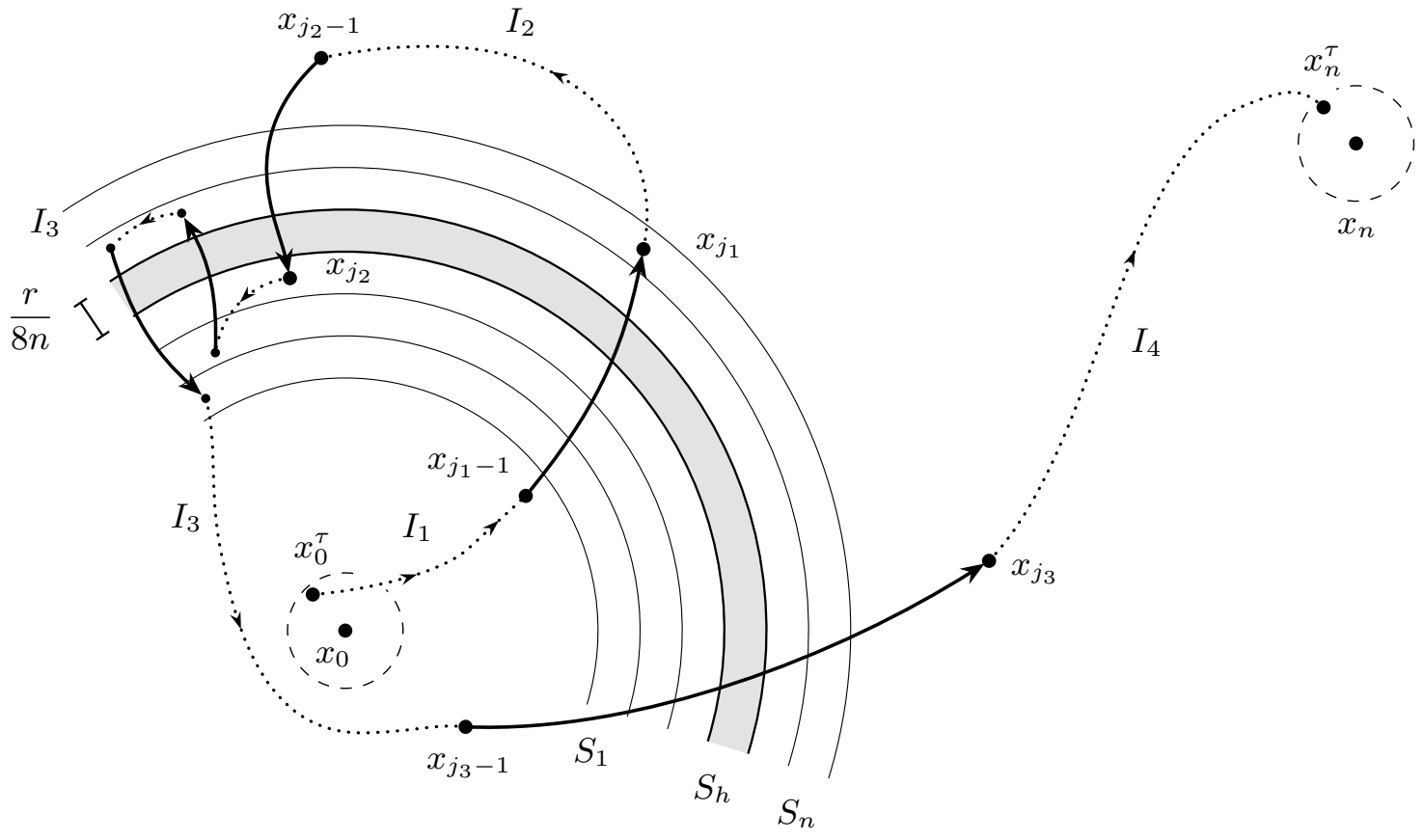

 \centering
 \scalebox{.75}{\ShellPathPicture{0}}
 \captionsetup{justification=centering}
 \caption{The four phases of a path in $X^{(k)}_{E,\boldsymbol j}$.}
 \label{fig:shell-crossings}
\end{figure}

To eliminate these losses, we exploit the geometry of the contributing
paths left by our reduction. In Section~\ref{sec:geometry}, we construct $n$ disjoint shells centered at $x_0$. By the pigeonhole principle, at least one remains unvisited by a path with $n-1$ intermediate sites.
Since the endpoints lie on opposite sides of this unvisited shell,
the path must cross it outwards at least once, in order to eventually reach $x_n$. Our reduction only keeps paths that make an inward return (Lemma~\ref{lem:cut-cancellation}). This again forces an outward crossing (Figure~\ref{fig:shell-crossings}).
In this sense, we exploit not only the length but also
the direction of the steps of a path.
We then use Inclusion--exclusion to distinguish the unvisited shells
and crossing times
(Lemmas~\ref{lem:three-crossing-reduction}).

\begin{figure}[H]
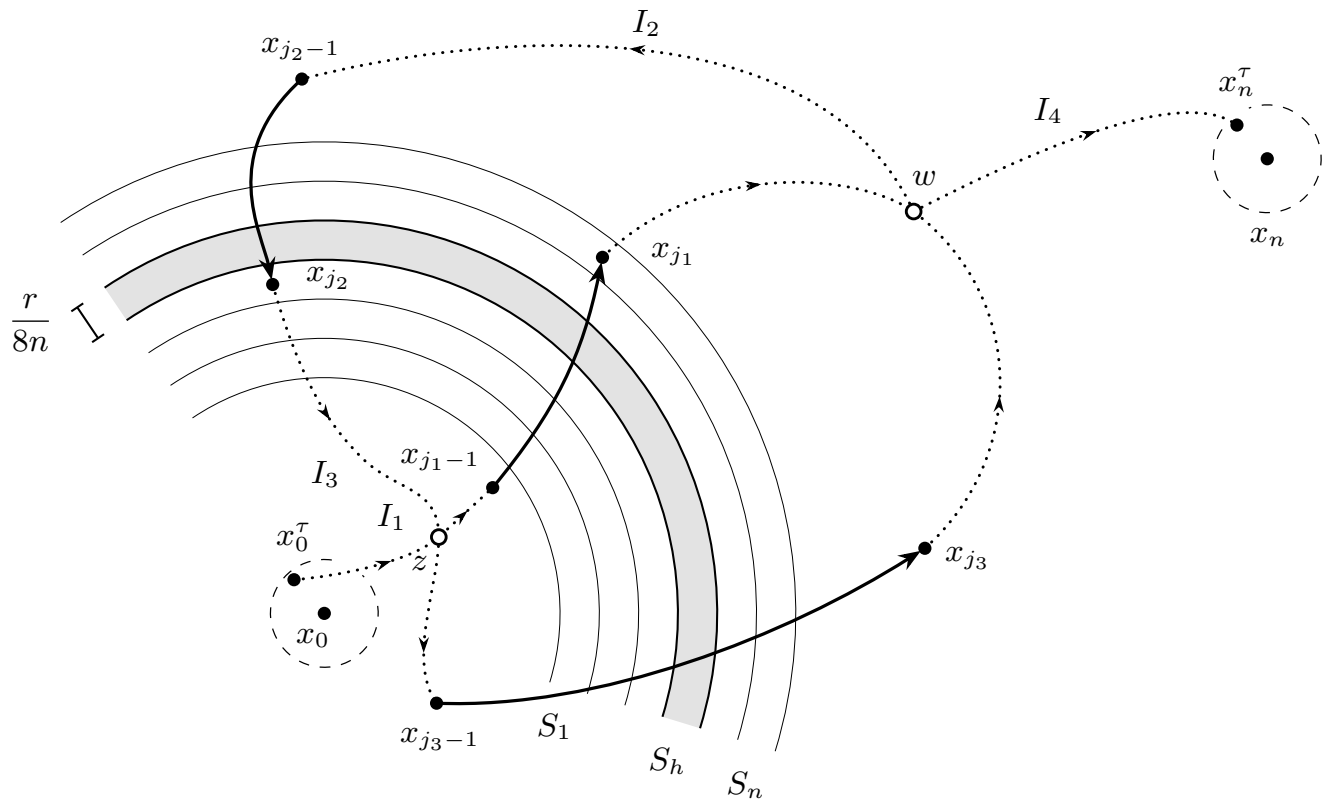

 \centering
 \scalebox{.675}{\ShellPathPicture{1}}
 \caption{A coupling time at the exterior Glauber point $w$ splits
 phase $I_2$.}
 \label{fig:marked-second-block}
\end{figure}

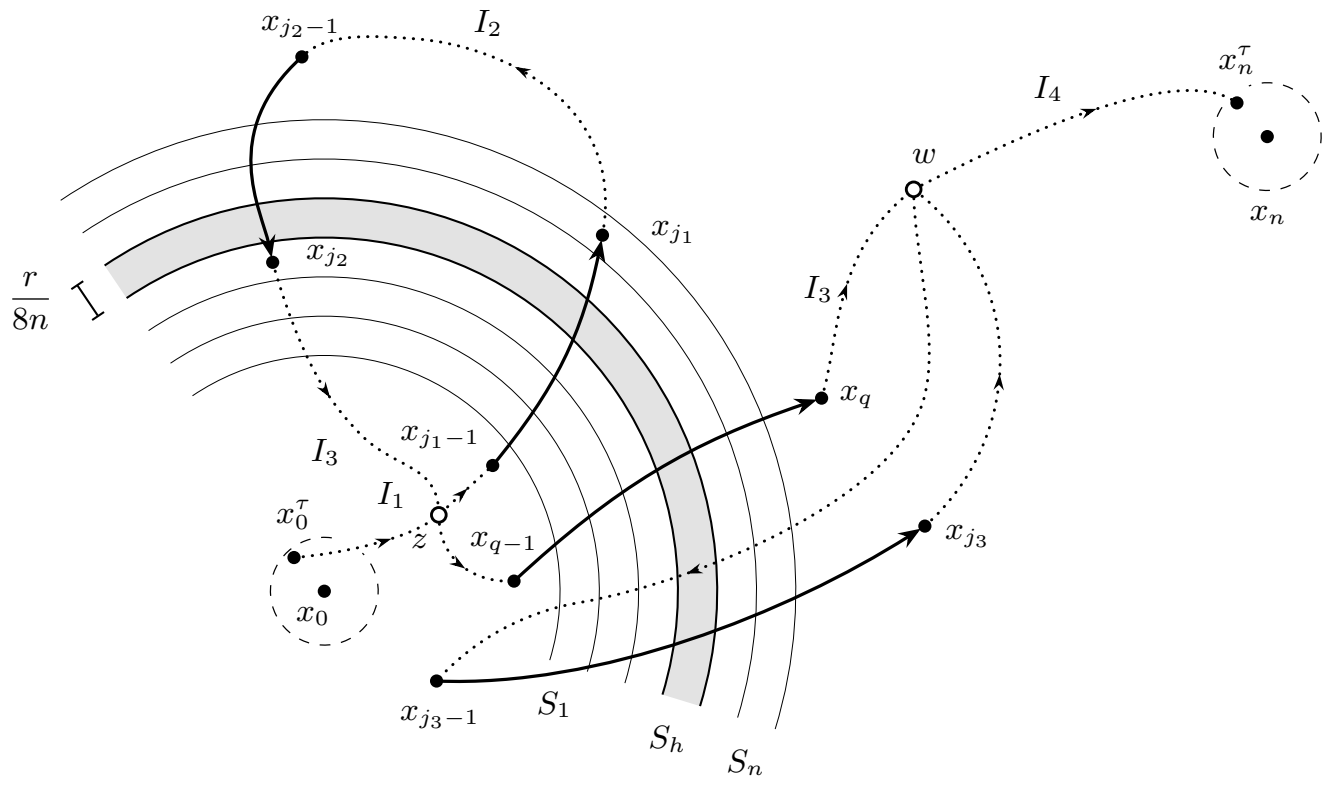
\begin{figure}[H]
  \centering
  \scalebox{.675}{%
  \begin{tikzpicture}[
    x=1.1cm,y=1.1cm,every node/.style={font=\small},
    block path/.style={draw=black,line width=.83pt,line cap=round,
      dash pattern=on 0pt off 2.45pt},
    direction/.style={postaction={decorate},decoration={markings,
      mark=at position #1 with {\arrow{Stealth[length=1.55mm,width=1mm]}}}},
    block name/.style={inner sep=1pt},
    visit/.style={circle,draw=black,fill=white,line width=.8pt,
      inner sep=0pt,minimum size=4.1pt}
  ]
    \path[use as bounding box] (-3.05,-2.04) rectangle (9.69,5.18);
    \ShellGeometry
    \coordinate (z) at (1.02,.68);
    \coordinate (w) at (5.25,3.58);
    \coordinate (outU) at (1.69,.09);
    \coordinate (outV) at (4.43,1.72);

    \draw[block path,postaction={decorate},decoration={markings,
      mark=at position .44 with {\arrow{Stealth[length=1.55mm,width=1mm]}},
      mark=at position .85 with {\arrow{Stealth[length=1.55mm,width=1mm]}}}]
      (x0t) .. controls (.12,.33) and (.78,.46) .. (z) -- (a1);

    \BlockTrail{.48}{(b1) .. controls (2.70,4.40) and (1.50,4.87) .. (.82,4.92)
      .. controls (.48,4.945) and (.02,4.99) .. (a2)}

    \BlockTrail{.47}{(b2) .. controls (-.16,1.88) and (.15,1.58) .. (.32,1.40)
      .. controls (.63,1.08) and (1.02,1.14) .. (z)}
    \BlockTrail{.55}{(z) .. controls (1.02,.25) and (1.37,.07) .. (outU)}
    \draw[shell jump] (outU) to[bend left=12] (outV);
    \BlockTrail{.50}{(outV) .. controls (4.59,2.21) and (4.51,3.02) .. (w)}

    \BlockTrail{.65}{(w)
      .. controls (5.25,3.01) and (5.49,2.25) .. (5.34,1.71)
      .. controls (5.10,.85) and (3.40,.10) .. (2.28,-.10)
      .. controls (1.80,-.18) and (1.34,-.42) .. (a3)}

    \BlockTrail{.45}{(b3) .. controls (6.24,1.37) and (6.28,2.79) .. (w)}
    \BlockTrail{.58}{(w) .. controls (6.16,4.05) and (7.62,4.73) .. (xnt)}

    \ShellCrossings
    \ShellAnnotations
    \foreach \p in {outU,outV}
      \node[shell vertex] at (\p) {};
    \node[visit] at (z) {};
    \node[visit] at (w) {};
    \node[inner sep=.7pt,below left=1.5pt,xshift=-.6pt,yshift=-3pt] at (z) {$z$};
    \node[inner sep=.7pt,above=2.5pt,xshift=3pt,yshift=4pt] at (w) {$w$};
    \node[block name] at (.60,.86) {$I_1$};
    \node[block name] at (1.46,5.06) {$I_2$};
    \node[block name] at (.01,1.24) {$I_3$};
    \node[block name] at (6.45,4.48) {$I_4$};
    \node[shell label] at (1.60,.43) {$x_{q-1}$};
    \node[shell label,anchor=west] at (4.56,1.73) {$x_q$};
    \node[block name] at (4.40,2.69) {$I_3$};
  \end{tikzpicture}}
  \caption{When $F_w\cap I_2=\varnothing$, two consecutive coupling times
  at different Glauber points lie in $I_3$. The figure shows the
  case $x_a^\tau=z$ and $x_b^\tau=w$, with the first crossing
  between them at time $q$.}
  \label{fig:unmarked-second-block}
\end{figure}

The three crossing times divide the path into four consecutive phases $I_1,I_2,I_3,I_4$.
We centre the products over the initial and final phases
(Lemma~\ref{lem:four-blocks}) and apply the Glauber expansion
(Lemma~\ref{lem:two-site-resampling}), singling out two sites,
one on each side of the shell, which we call \emph{Glauber points}.
Inclusion--exclusion then allows us to fix \emph{coupling times}
at the Glauber points without excluding visits at other times
(Lemmas~\ref{lem:couplings} and~\ref{lem:coupling-times}). We separate the crossing
kernels by Fourier inversion (Lemma~\ref{lem:crossing-fourier}) and
combine these representations in Lemma~\ref{lem:marked-visits}.
If the first intermediate phase $I_2$ contains a coupling time
at the exterior Glauber point, we split that phase at this time
(Lemma~\ref{lem:marked-second-block} and Figure~\ref{fig:marked-second-block}).
Otherwise, both Glauber points have coupling times in the second
intermediate phase $I_3$.
We isolate an additional crossing between two such times (Lemma~\ref{lem:extra-crossing}), whose decay pays for
the extra cost of summing over phase $I_2$
(Lemma~\ref{lem:unmarked-second-block} and Figure~\ref{fig:unmarked-second-block}).
In both cases, summing over the path segments yields three
functions at each Glauber point. By stationarity of $\sigma$
and translation invariance of $K$, we average over common
translations of the endpoints
(Lemma~\ref{lem:translation-limit}).
Applying H\"older's inequality with exponent two in the common
translation variable and using the $\ell^2$ operator norm bounds,
we reduce the estimate to the $\ell^2$ norms of the products
of the three functions at each Glauber point.
H\"older's inequality with exponent six then gives a volume factor
$(r^{d/6})^6=r^d$, which is cancelled by the normalization of the
translation average. Together with the integrable Fourier decay
(Lemmas~\ref{lem:phi-norm} and~\ref{lem:crossing-norms}),
this preserves the decay from the three crossings
(Lemma~\ref{lem:final-reduction}).

Our search for the proof was inspired by Otto's talk~\cite{Otto},
whose title captures what we see as the guiding philosophy
of this program: ``more geometry and less combinatorics.''

\section{Linking Geometry and Probability}\label{sec:geometry}

We use the geometry of paths crossing an unvisited shell to discard
vanishing probabilistic contributions and reduce the sum to fixed
choices of unvisited shells and crossing times.

\subsection{Geometric Setup}
We exploit the invariance of the unreduced sum under common translations
of the endpoints by averaging over the set of admissible translations $T_r=\{\tau\in\mathbb Z^d:|\tau|\le r/100\}$.
The normalization by $|T_r|\ge c_dr^d$ will cancel the volume factor $r^d$
in the estimates of Section~\ref{sec:deterministic}. Here, the radius is chosen so that the translated endpoints remain
on opposite sides of each of the shells constructed below. For each translation $\tau\in T_r$ and path
$(x_1,\ldots,x_{n-1})\in(\mathbb Z^d)^{n-1}$,
denote the path with translated endpoints by
\begin{equation*}
    x_i^\tau=
    \begin{cases}
        x_0+\tau, & \text{for }i=0,\\
        x_i, & \text{for }i=1,\ldots,n-1, \\
        x_n+\tau, & \text{for }i=n.\\
    \end{cases}
\end{equation*}
To work with finite sums throughout, for $k\ge2r+2$, define the truncated path space
\begin{equation*}
 X^{(k)}=\bigl\{(x_1,\ldots,x_{n-1})\in(\mathbb Z^d)^{n-1}:
                  \max_{1\le i<n}|x_i-x_0|\le k\bigr\}.
\end{equation*}

With this notation, the proof of~\eqref{eq:path-endpoint}
reduces to the following.
\begin{lemma}\label{lem:translation-limit}
If the estimate
\begin{equation}\label{eq:translation-average}
 \left|\frac{1}{|T_r|}\sum_{\tau\in T_r}
 f_{X^{(k)}}(x_0^\tau,x_n^\tau)\right|\le C_d^n(1+r)^{-3d}
\end{equation}
holds for each $k\ge2r+2$, then~\eqref{eq:path-endpoint} holds.
\end{lemma}
\begin{proof}
For each translation $\tau\in T_r$, stationarity of $\sigma$
and translation invariance of $K$ give
\begin{equation}\label{eq:translation-invariance}
     f_{(\mathbb Z^d)^{n-1}}(x_0,x_n)
    =f_{(\mathbb Z^d)^{n-1}}(x_0^\tau,x_n^\tau).
\end{equation}
By absolute convergence of the path sum,
\begin{equation}\label{eq:truncation-limit}
    f_{(\mathbb Z^d)^{n-1}}(x_0^\tau,x_n^\tau)
    =\lim_{k\to\infty}f_{X^{(k)}}(x_0^\tau,x_n^\tau).
\end{equation}
Combining~\eqref{eq:translation-invariance}
and~\eqref{eq:truncation-limit}, we may pass to the limit in~\eqref{eq:translation-average}, which gives~\eqref{eq:path-endpoint}.
\end{proof}
We now construct $n$ shells centred at $x_0$. For $h=1,\ldots,n$, let
\begin{equation*}
    S_h=\{y\in\mathbb Z^d:\rho_h\le |y-x_0|<\rho_h+\lambda\},
\end{equation*}
with width $\lambda=r/(8n)$
and inner radius $\rho_h=r/8+(h-1)\lambda$, together with the interior and exterior regions
\begin{equation*}
 U_h=\{y\in\mathbb Z^d:|y-x_0|<\rho_h\}
 \quad\text{and}\quad
 V_h=\{y\in\mathbb Z^d:|y-x_0|\ge\rho_h+\lambda\}.
\end{equation*}
For each translation $\tau\in T_r$ and shell index $h\in\{1,\ldots,n\}$, the translated endpoints satisfy
\begin{equation*}
 |x_0^\tau-x_0|\le r/100<\rho_h
 \quad\text{and}\quad
 |x_n^\tau-x_0|\ge 99r/100>\rho_h+\lambda,
\end{equation*}
so they do indeed remain in their respective regions $U_h$ and $V_h$.

From now on, fix $k$ as in Lemma~\ref{lem:translation-limit}. The remaining task is to prove~\eqref{eq:translation-average}.

\subsection{Probabilistic Reduction}
For each translation $\tau\in T_r$, a path in $X^{(k)}$ from $x_0^\tau$ to $x_n^\tau$ has $n-1$
intermediate sites. Since the $n$ shells are disjoint, by the pigeonhole principle, it leaves at least
one of them unvisited. Since $x_0^\tau$ and $x_n^\tau$ lie on opposite
sides of that shell, it must be crossed outwards at least once.
If the path never returns, its contribution to $f_{X^{(k)}}$ vanishes.
This is a special case of the reducibility used in Bourgain's approach.
\begin{lemma}\label{lem:cut-cancellation}
Fix a translation $\tau\in T_r$ and a shell index $h\in\{1,\ldots,n\}$. Consider a path $(x_1^\tau,\ldots,x_{n-1}^\tau)\in X^{(k)}$ from $x_0^\tau$ to $x_n^\tau$. Assume it avoids $S_h$ and never returns to
$U_h$ after its first visit to $V_h$. Then it has vanishing probabilistic contribution
\begin{equation*}
 P\sigma(x_0^\tau)P^\perp\sigma(x_1^\tau)\ldots P^\perp\sigma(x_n^\tau)=0.
\end{equation*}
\end{lemma}

\begin{proof}
Let $q=\min\{i\in\{1,\ldots,n\}:x_i^\tau\in V_h\}$ be the first time the path enters $V_h$.
Then $\{x_0^\tau,\ldots,x_{q-1}^\tau\}\subseteq U_h$ and, by assumption,
$\{x_q^\tau,\ldots,x_n^\tau\}\subseteq V_h$.
Therefore, we have
\begin{align*}
 P\sigma(x_0^\tau)P^\perp\sigma(x_1^\tau)\ldots P^\perp\sigma(x_n^\tau)&=
 P\!\left(\big(\sigma(x_{q-1}^\tau)P^\perp\ldots P^\perp\sigma(x_0^\tau)\big)
          \big(P^\perp\sigma(x_q^\tau)\ldots P^\perp\sigma(x_n^\tau)\big)\right)\\&=
 \big(P\sigma(x_{q-1}^\tau)P^\perp\ldots P^\perp\sigma(x_0^\tau)\big)
 \big(PP^\perp\sigma(x_q^\tau)\ldots P^\perp\sigma(x_n^\tau)\big)=0,
\end{align*}
where the first equality follows by self-adjointness of $P^\perp$, the second equality by independence and the third equality by $PP^\perp=0$.
\end{proof}

We discard the paths identified in Lemma~\ref{lem:cut-cancellation}
and distinguish the remaining paths by the shells they avoid and their
crossing times. For each nonempty set of shell indices $E\subseteq\{1,\ldots,n\}$ and triple of crossing times $\boldsymbol j=(j_1,j_2,j_3)$ with $1\le j_1<j_2<j_3\le n$, set $h=\min E$ and
\begin{equation*}
 X^{(k)}_{E,\boldsymbol j}=\left\{(x_1,\ldots,x_{n-1})\in X^{(k)}:
 \begin{aligned}
 &x_i\notin\textstyle\bigcup_{e\in E} S_e
     &&\text{for }i\in\{1,\ldots,n-1\}\\
 &x_i\in U_h
     &&\text{for }i\in\{1,\ldots,j_1-1\}\cup\{j_2,j_3-1\}\\
 &x_i\in V_h
     &&\text{for }i\in\{j_1,\ldots,j_2-1\}\cup\{j_3,\ldots,n-1\}
 \end{aligned}\right\}.
\end{equation*}
The indices $j_1,j_2,j_3$ record the first exit from $U_h$, the first
return to $U_h$ and the last exit from $U_h$, respectively. More precisely,
for each translation $\tau\in T_r$ and each path in $X^{(k)}_{E,\boldsymbol j}$,
\begin{equation*}
\begin{aligned}
 j_1&=\min\{i\in\{1,\ldots,n\}:x_i^\tau\in V_h\},\\
 j_2&=\min\{i\in\{j_1+1,\ldots,n\}:x_i^\tau\in U_h\},\\j_3
 &=\max\{i\in\{j_2+1,\ldots,n\}:x_{i-1}^\tau\in U_h,\ x_i^\tau\in V_h\}.
\end{aligned}
\end{equation*}
At each of these three events, the path makes a step of length at least
$\lambda$ across $S_h$. These crossing times divide the path into the initial phase $I_1$,
the intermediate phases $I_2$ and $I_3$ and the final phase $I_4$:
\begin{equation*}
\begin{aligned}
 I_1=\{0,\ldots,j_1-1\}, I_2=\{j_1,\ldots,j_2-1\},
 I_3=\{j_2,\ldots,j_3-1\}, I_4=\{j_3,\ldots,n\}.
\end{aligned}
\end{equation*}
Thus the path lives in $U_h$ during $I_1$, in $V_h$ during $I_2$ and $I_4$, and may make further crossings between both regions during $I_3$.

\begin{lemma}\label{lem:three-crossing-reduction}
For each translation $\tau\in T_r$,
\begin{equation*}
 f_{X^{(k)}}(x_0^\tau,x_n^\tau)
 =\sum_{\varnothing\ne E\subseteq\{1,\ldots,n\}}(-1)^{|E|+1}
   \sum_{1\le j_1<j_2<j_3\le n}
   f_{X^{(k)}_{E,\boldsymbol j}}(x_0^\tau,x_n^\tau).
\end{equation*}
\end{lemma}

\begin{proof}
Fix a translation $\tau\in T_r$ and a path $(x_1,\ldots,x_{n-1})\in X^{(k)}$.
Since the $n$ shells are disjoint and the path has only $n-1$
intermediate sites, at least one shell remains unvisited.
Inclusion--exclusion over the unvisited shells gives
\begin{equation}\label{eq:unvisited-shells}
\begin{aligned}
 1=1-\prod_{h=1}^n\left(1-\prod_{i=1}^{n-1}
    \mathbf1_{S_h^c}(x_i)\right)=\sum_{\varnothing\ne E\subseteq\{1,\ldots,n\}}(-1)^{|E|+1}
    \prod_{h\in E}\prod_{i=1}^{n-1}\mathbf1_{S_h^c}(x_i).
\end{aligned}
\end{equation}
We only keep the path in the sum if it has non-vanishing probabilistic contribution. Lemma~\ref{lem:cut-cancellation} then forces a return across each unvisited shell, and in particular, for each set $E$ in~\eqref{eq:unvisited-shells},
\begin{equation}\label{eq:crossing-time-partition}
 \prod_{h\in E}\prod_{i=1}^{n-1}\mathbf1_{S_h^c}(x_i)
 =\sum_{1\le j_1<j_2<j_3\le n}
   \mathbf1_{X^{(k)}_{E,\boldsymbol j}}(x_1,\ldots,x_{n-1}).
\end{equation}
Inserting~\eqref{eq:unvisited-shells} and~\eqref{eq:crossing-time-partition}
into the path sum gives the claim.
\end{proof}
Our remaining task of proving~\eqref{eq:translation-average} now reduces to the following estimate.
\begin{lemma}\label{lem:one-path-class}
If
\begin{equation}\label{eq:one-path-class}
 \left|\frac{1}{|T_r|}\sum_{\tau\in T_r}
 f_{X^{(k)}_{E,\boldsymbol j}}(x_0^\tau,x_n^\tau)\right|
 \le C_d^n r^{-3d}
\end{equation}
holds for each nonempty set of shell indices $E\subseteq\{1,\ldots,n\}$ and each triple of crossing times $\boldsymbol j=(j_1,j_2,j_3)$ with $1\le j_1<j_2<j_3\le n$, then~\eqref{eq:translation-average} holds for the fixed $k$.
\end{lemma}
\begin{proof}
Combining Lemma~\ref{lem:three-crossing-reduction} with~\eqref{eq:one-path-class},
we obtain
\begin{equation*}
\begin{aligned}
 \left|\frac1{|T_r|}\sum_{\tau\in T_r}
 f_{X^{(k)}}(x_0^\tau,x_n^\tau)\right|
 &\le
 \sum_{\varnothing\ne E\subseteq\{1,\ldots,n\}}
 \sum_{1\le j_1<j_2<j_3\le n}
 \left|\frac1{|T_r|}\sum_{\tau\in T_r}
 f_{X^{(k)}_{E,\boldsymbol j}}(x_0^\tau,x_n^\tau)\right|\\
 &\le (2^n-1)\binom n3 C_d^n r^{-3d}\le C_d^n(1+r)^{-3d},
\end{aligned}
\end{equation*} which is~\eqref{eq:translation-average}.
\end{proof}

From now on, fix a set of shell indices $E$ and crossing times $\boldsymbol j$ as in Lemma~\ref{lem:one-path-class}. As in the definition of $X^{(k)}_{E,\boldsymbol j}$, we write $h=\min E$. The remaining task is to prove~\eqref{eq:one-path-class}.

\section{Reorganization of the Sum}\label{sec:expansion}
We reorganize the remaining sum in two steps. First, we use the
Glauber expansion and inclusion--exclusion to identify couplings
at two sites on opposite sides of $S_h$. Next, we separate the spatial
variables of the crossing kernels by Fourier inversion. Combining these
representations reduces the problem to an estimate on the sum over
the Glauber points, the common translations of the endpoints and the
intervening path segments.

\subsection{Probabilistic Reorganization}
\subsubsection{Centring Over the Initial and Final Phases}
Since each path in the remaining sum lives entirely in $U_h$
during $I_1$ and in $V_h$ during $I_4$, the family of random variables
visited during $I_1$ is independent of the family visited during $I_4$.
To exploit this spatial separation, we retain the projections $P^\perp=I-P$
at $j_1$ and $j_3$ to centre the products over $I_1$ and $I_4$
separately, while expanding all remaining ones.
Choosing $I$ leaves the coupling between the factors on either
side of the projection unchanged, whereas choosing $-P$
introduces a \emph{cut} between them.
We encode these cuts by introducing independent copies
of the family $\sigma$.

For each choice of cuts $F\subseteq\{1,\ldots,n\}\setminus\{j_1,j_3\}$,
set $\sigma_0=\sigma$.
Let $(\sigma_i)_{i\in F}$ be mutually independent copies of $\sigma$,
independent of $\sigma_0$.
Set $\sigma_i=\sigma_{i-1}$ for
$i\in\{1,\ldots,n\}\setminus F$.
Between consecutive cuts, we use the same family of random variables,
switching to an independent copy at each cut.

For a non-vanishing contribution, retaining these two centring projections
forces the initial and final phases to couple to the intermediate phases
on opposite sides of $S_h$.

\begin{lemma}\label{lem:four-blocks}
For each translation $\tau\in T_r$ and each path $(x_1,\ldots,x_{n-1})\in X^{(k)}_{E,\boldsymbol j}$,
\begin{equation*}
\begin{aligned}
 P\sigma(x_0^\tau)&P^\perp\sigma(x_1^\tau)\ldots P^\perp\sigma(x_n^\tau)\\
 &=\sum_{F\subseteq\{1,\ldots,n\}\setminus\{j_1,j_3\}}(-1)^{|F|}
 P\!\left(
   \biggl(P^\perp\prod_{i\in I_1}\sigma_i(x_i^\tau)\biggr)
   \prod_{i\in I_2\cup I_3}\sigma_i(x_i^\tau)\,
   \biggl(P^\perp\prod_{i\in I_4}\sigma_i(x_i^\tau)\biggr)\right).
\end{aligned}
\end{equation*}
\end{lemma}
\begin{proof}
For each choice of cuts $F$ and times $0\le a\le b\le n$, order the times in $F\cap\{a+1,\ldots,b\}$ as $q_1<\ldots<q_m$ and set
$q_0=a$ and $q_{m+1}=b+1$.
By construction of the independent copies of $\sigma$,
\begin{equation}\label{eq:cut-factorization}
\begin{aligned}
 P\prod_{i=a}^{b}\sigma_i(x_i^\tau)
 &=\prod_{s=0}^{m}
 \biggl(P\prod_{i=q_s}^{q_{s+1}-1}\sigma(x_i^\tau)\biggr).
\end{aligned}
\end{equation}
Expanding all projections $P^\perp=I-P$, we group the terms
according to their cuts $F$ outside $\{j_1,j_3\}$.
Applying~\eqref{eq:cut-factorization} to the intervals determined
by each of the four possible choices of cuts at $j_1$ and $j_3$,
we obtain
\begin{equation*}
\begin{aligned}
P&\sigma(x_0^\tau)P^\perp\sigma(x_1^\tau)
 \ldots P^\perp\sigma(x_n^\tau)\\
 &=\sum_{F\subseteq\{1,\ldots,n\}\setminus\{j_1,j_3\}}
 (-1)^{|F|}
 \Biggl(
 P\prod_{i=0}^{n}\sigma_i(x_i^\tau)-
 \biggl(P\prod_{i=0}^{j_1-1}\sigma_i(x_i^\tau)\biggr)
 \biggl(P\prod_{i=j_1}^{n}\sigma_i(x_i^\tau)\biggr)\\
 &\qquad\quad -
 \biggl(P\prod_{i=0}^{j_3-1}\sigma_i(x_i^\tau)\biggr)
 \biggl(P\prod_{i=j_3}^{n}\sigma_i(x_i^\tau)\biggr)+
 \biggl(P\prod_{i\in I_1}\sigma_i(x_i^\tau)\biggr)
 \biggl(P\prod_{i\in I_2\cup I_3}\sigma_i(x_i^\tau)\biggr)
 \biggl(P\prod_{i\in I_4}\sigma_i(x_i^\tau)\biggr)
 \Biggr).
\end{aligned}
\end{equation*}
The claim follows by recombining the terms, again using \(P^\perp=I-P\).\end{proof}

\subsubsection{Glauber Expansion}
To identify the sites through which the phases are coupled,
we apply the Glauber calculus of~\cite{Duerinckx}
to the centred products in Lemma~\ref{lem:four-blocks}
for each fixed choice of cuts
$F\subseteq\{1,\ldots,n\}\setminus\{j_1,j_3\}$.
For a random variable $Y\in L^2(\Omega)$ measurable with respect
to $(\sigma_i)_{i=0}^n$, we define its Glauber derivative
at the site $v\in\mathbb Z^d$ by
\begin{equation*}
 D_vY=Y-\mathbb E\!\left[Y\,\middle|\,
 \sigma\big(\sigma_i(y):i\in\{0,\ldots,n\},\
 y\in\mathbb Z^d\setminus\{v\}\big)\right].
\end{equation*}
When applied to a product of random variables $\sigma_i(x_i^\tau)$,
$D_v$ centres the subproduct of all factors evaluated at $v$,
leaving the remaining factors unchanged.

We resample the random variables in the intermediate phases $I_2$ and $I_3$
to decouple them from the initial and final phases $I_1$ and $I_4$.
Since the two couplings occur on opposite sides of the shell,
we use separate parameters $s$ and $t$ for
$U_h$ and $V_h$, respectively, interpolating between retaining
the original random variables and replacing them by independent copies
in the intermediate phases.

For interpolation parameters $s,t\in[0,1]$, let $(\chi_y)_{y\in\mathbb Z^d}$
be independent Bernoulli random variables, independent of
$(\sigma_i)_{i=0}^n$, with
\begin{equation*}
 P\chi_y=\mathbf1_{\{|y-x_0|\le k\}}
 \big((1-s)\mathbf1_{U_h}(y)+(1-t)\mathbf1_{V_h}(y)\big).
\end{equation*}
The variable $\chi_y$ determines whether we resample at $y$:
if $\chi_y=0$, we retain the original random variables at $y$,
whereas if $\chi_y=1$, we replace $(\sigma_i(y))_{i=0}^n$
by an independent copy.

To preserve the identifications $\sigma_i=\sigma_{i-1}$ between consecutive
cuts, we introduce independent replacement random variables only at times
in $\{0\}\cup F$. Let $(\xi_{i,y})_{i\in\{0\}\cup F,\,y\in\mathbb Z^d}$ be mutually
independent copies of $\sigma(0)$, independent of
$(\sigma_i)_{i=0}^n$ and $(\chi_y)_{y\in\mathbb Z^d}$,
and define the resampled random variables at each site $y\in\mathbb Z^d$ by
\begin{equation*}
\begin{alignedat}{2}
 \sigma'_i(y)&=(1-\chi_y)\sigma_i(y)+\chi_y\xi_{i,y}
      &\qquad& \text{for }i\in\{0\}\cup F,\\
 \sigma'_i(y)&=\sigma'_{i-1}(y)
      && \text{for }i\in\{1,\ldots,n\}\setminus F.
\end{alignedat}
\end{equation*}
By construction, $(\sigma'_i)_{i=0}^n$ has the same joint law
as $(\sigma_i)_{i=0}^n$, while their coupling depends on $s$ and $t$.
For $s=t=1$, the resampled random variables coincide with the original ones,
whereas for $s=t=0$, they are independent of the original random variables
on all sites visited by the path.

The following expansion singles out the Glauber points $z\in U_h$
and $w\in V_h$ through which the initial and final phases are coupled
to the intermediate phases.

\begin{lemma}\label{lem:two-site-resampling}
For each choice of cuts $F\subseteq\{1,\ldots,n\}\setminus\{j_1,j_3\}$, each translation $\tau\in T_r$ and each path $(x_1,\ldots,x_{n-1})\in X^{(k)}_{E,\boldsymbol j}$ from $x_0^\tau$ to $x_n^\tau$, we have
\begin{equation*}
\begin{gathered}
 P\!\Biggl(
 \biggl(P^\perp\prod_{i\in I_1}\sigma_i(x_i^\tau)\biggr)
 \prod_{i\in I_2\cup I_3}\sigma_i(x_i^\tau)\,
 \biggl(P^\perp\prod_{i\in I_4}\sigma_i(x_i^\tau)\biggr)
 \Biggr)
\\
\begin{aligned}
 &=\int_0^1\!\int_0^1
 \sum_{\substack{z\in U_h:\\|z-x_0|\le k}}
 \sum_{\substack{w\in V_h:\\|w-x_0|\le k}}
 P\!\Biggl(
 \biggl(D_z\prod_{i\in I_1}\sigma_i(x_i^\tau)\biggr)
 \biggl(D_w\prod_{i\in I_4}\sigma_i(x_i^\tau)\biggr)
 \\
 &\qquad\qquad\times
 \prod_{\substack{i\in I_2\cup I_3:\\x_i^\tau\in\{z,w\}}}\sigma_i(x_i^\tau)
 \prod_{\substack{i\in I_2\cup I_3:\\x_i^\tau\notin\{z,w\}}}\sigma'_i(x_i^\tau)
 \Biggr)\,ds\,dt.
\end{aligned}
\end{gathered}
\end{equation*}
\end{lemma}

\begin{proof}
For each site $v\in\mathbb Z^d$, collect the factors evaluated
at $v$ during the initial and final phases and during the
intermediate phases, respectively, by setting
\begin{equation*}
 A_v=\prod_{\substack{i\in I_1\cup I_4:\\x_i^\tau=v}}\sigma_i(v)
 \qquad\text{and}\qquad
 B_v=\prod_{\substack{i\in I_2\cup I_3:\\x_i^\tau=v}}\sigma_i(v).
\end{equation*}
To interpolate between the coupled and decoupled contributions
at $v$, define
\begin{equation*}
 h_v(s)=sP(A_vB_v)+(1-s)(PA_v)(PB_v).
\end{equation*}
Since the path lives in $U_h$ during $I_1$ and in $V_h$ during $I_4$,
and avoids $S_h$ throughout, we have
\begin{equation}\label{eq:resampling-factorization}
\begin{aligned}
P\!\Biggl(
 \biggl(P^\perp\prod_{v\in U_h}A_v\biggr)
 \prod_{v\in\mathbb Z^d}B_v
 \biggl(P^\perp\prod_{v\in V_h}A_v\biggr)
 \Biggr)
 &=\prod_{S\in\{U_h,V_h\}}
 P\!\left(
 \biggl(P^\perp\prod_{v\in S}A_v\biggr)
 \prod_{v\in S}B_v
 \right)
 \\
 &=\prod_{S\in\{U_h,V_h\}}
 \left(
 \prod_{v\in S}h_v(1)-\prod_{v\in S}h_v(0)
 \right),
\end{aligned}
\end{equation}
where the first equality follows by independence of the random variables
on opposite sides of the shell, and the second by expanding
$P^\perp=I-P$ and using independence of the random variables at distinct sites.

Since all sites of the path lie within distance $k$ of $x_0$,
the last expression in~\eqref{eq:resampling-factorization} can be
rewritten as
\begin{equation}\label{eq:resampling-interpolation}
\begin{aligned}
 \prod_{S\in\{U_h,V_h\}}
 \left(
 \prod_{v\in S}h_v(1)-\prod_{v\in S}h_v(0)
 \right)&=\prod_{S\in\{U_h,V_h\}}
 \int_0^1
 \sum_{\substack{z\in S:\\|z-x_0|\le k}}
 h'_z(s)\prod_{v\in S\setminus\{z\}}h_v(s)\,ds\\
 &=\int_0^1\!\int_0^1
 \sum_{\substack{z\in U_h:\\|z-x_0|\le k}}
 \sum_{\substack{w\in V_h:\\|w-x_0|\le k}}
 h'_z(s)h'_w(t)
 \prod_{v\notin\{z,w\}}h_v(1-P\chi_v)\,ds\,dt,
\end{aligned}
\end{equation}
where the first equality follows by the fundamental theorem of
calculus and the product rule, and the second from the definition
of $\chi_v$, since $1-P\chi_v$ equals $s$ at visited sites in $U_h$
and $t$ at visited sites in $V_h$.

We express the integrand in~\eqref{eq:resampling-interpolation}
in terms of the resampled random variables.
Conditioning on $\chi_v$, we have
\begin{equation}\label{eq:resampling-product}
\begin{aligned}
 P\!\left(
 A_v\prod_{\substack{i\in I_2\cup I_3:\\x_i^\tau=v}}
 \sigma'_i(v)
 \right)
 =(1-P\chi_v)P(A_vB_v)
   +(P\chi_v)(PA_v)(PB_v)=h_v(1-P\chi_v),
\end{aligned}
\end{equation}
where the first equality follows since the replacement random variables
are independent of the original random variables and preserve
their joint law.

Differentiating $h_v$, we obtain
\begin{equation}\label{eq:covariance-derivative}
 h'_v(s)=P(A_vB_v)-(PA_v)(PB_v)
 =P\big((P^\perp A_v)B_v\big).
\end{equation}
Moreover, by independence at distinct sites, for $S\in\{U_h,V_h\}$
and $z\in S$,
\begin{equation}\label{eq:glauber-product}
 D_z\prod_{v\in S}A_v
 =(A_z-PA_z)\prod_{v\in S\setminus\{z\}}A_v
 =(P^\perp A_z)\prod_{v\in S\setminus\{z\}}A_v.
\end{equation}
Combining~\eqref{eq:resampling-product}, \eqref{eq:covariance-derivative}
and~\eqref{eq:glauber-product} and using independence at distinct sites,
we obtain
\begin{equation}\label{eq:glauber-integrand}
\begin{aligned}
 h'_z&(s)h'_w(t)
 \prod_{v\notin\{z,w\}}h_v(1-P\chi_v)\\
 &=P\!\Biggl(
 \bigg(D_z\prod_{i\in I_1}\sigma_i(x_i^\tau)\bigg)
 \bigg(D_w\prod_{i\in I_4}\sigma_i(x_i^\tau)\bigg)
 \prod_{\substack{i\in I_2\cup I_3:\\x_i^\tau\in\{z,w\}}}
 \sigma_i(x_i^\tau)
 \prod_{\substack{i\in I_2\cup I_3:\\x_i^\tau\notin\{z,w\}}}
 \sigma'_i(x_i^\tau)
 \Biggr).
\end{aligned}
\end{equation}
Inserting~\eqref{eq:glauber-integrand} into~\eqref{eq:resampling-interpolation}
gives the claim.
\end{proof}

\subsubsection{Coupling Conditions at the Glauber Points}\label{sec:coupling-conditions}
The Glauber expansion identifies the two Glauber points but leaves
the times of the couplings unspecified.
For each translation $\tau\in T_r$, path
$(x_1,\ldots,x_{n-1})\in X^{(k)}_{E,\boldsymbol j}$
and site $v\in\mathbb Z^d$, denote the visit times at $v$ by
\begin{equation*}
 T_v=\{i\in\{0,\ldots,n\}:x_i^\tau=v\}.
\end{equation*}
To factor out the expectations at the Glauber points and
incorporate the restrictions of the path class into the
operator products, we introduce the following multipliers:
For each choice of cuts $F\subseteq\{1,\ldots,n\}\setminus\{j_1,j_3\}$,
interpolation parameters $s,t\in[0,1]$, disjoint time sets
$F_z,F_w\subseteq\{0,\ldots,n\}$ and subsets $J_z\subseteq F_z$ and
$J_w\subseteq F_w$, define $b_i(y)$ for $i=0,\ldots,n$ and $y\in\mathbb Z^d$
as follows.

To enforce the restrictions on the intermediate sites, set
\begin{equation*}
 b_i(y)=0
 \quad\textnormal{if $i\in\{1,\ldots,n-1\}$ and
 $y\notin\big\{x_i:(x_1,\ldots,x_{n-1})
 \in X^{(k)}_{E,\boldsymbol j}\big\}$.}
\end{equation*}
At all other sites, we set the multiplier to one at
the times whose random variables are to be included in the
expectations at the Glauber points, and retain the original
or resampled random variables at the remaining times:
\begin{equation*}
 b_i(y)=
 \begin{cases}
 1, & \text{if }i\in J_z\cup J_w,\\
 \sigma_i(y), & \text{if }i\in(I_1\cup I_4)\setminus(J_z\cup J_w),\\
 \sigma'_i(y), & \text{if }i\in(I_2\cup I_3)\setminus(J_z\cup J_w).
 \end{cases}
\end{equation*}
Since $|b_i|\le1$, the operator norms of the path segments
are controlled by those of the individual kernels.
Moreover, the multipliers do not depend on $z$ and $w$,
so these bounds can be used when summing over the Glauber points.

Fixing the exact visit times allows us to factor out the
expectations at the Glauber points, but introduces exclusion
conditions depending on $z$ and $w$.
Inclusion--exclusion replaces these exclusion conditions by additional
prescribed visits.
We call the constraints $x_i^\tau=v$ for $i\in F_v$ and $v\in\{z,w\}$
the \emph{coupling conditions} and the times in $F_v$ the coupling times.

\begin{lemma}\label{lem:couplings}
For each choice of cuts $F\subseteq\{1,\ldots,n\}\setminus\{j_1,j_3\}$,
interpolation parameters $s,t\in[0,1]$, a translation $\tau\in T_r$, a
path $(x_1,\ldots,x_{n-1})\in X^{(k)}_{E,\boldsymbol j}$ from $x_0^\tau$ to $x_n^\tau$,
and Glauber points $z\in U_h$, $w\in V_h$ with $|z-x_0|\le k$ and $|w-x_0|\le k$,
we have
\begin{equation}\label{eq:couplings}
\begin{aligned}
 &P\!\Biggl(
 \biggl(D_z\prod_{i\in I_1}\sigma_i(x_i^\tau)\biggr)
 \biggl(D_w\prod_{i\in I_4}\sigma_i(x_i^\tau)\biggr)
 \prod_{\substack{i\in I_2\cup I_3:\\x_i^\tau\in\{z,w\}}}\sigma_i(x_i^\tau)
 \prod_{\substack{i\in I_2\cup I_3:\\x_i^\tau\notin\{z,w\}}}\sigma'_i(x_i^\tau)
 \Biggr)\\
 &=\sum_{F_z\subseteq T_z}\sum_{F_w\subseteq T_w}
 \sum_{J_z\subseteq F_z}\sum_{J_w\subseteq F_w}
 (-1)^{|F_z\setminus J_z|+|F_w\setminus J_w|}\\
 &\qquad{}\times
 \prod_{v\in\{z,w\}}
 P\!\left(\biggl(P^\perp\prod_{i\in J_v\cap(I_1\cup I_4)}\sigma_i(0)\biggr)
             \prod_{i\in J_v\cap(I_2\cup I_3)}\sigma_i(0)\right)
 \biggl(P\prod_{i=0}^n b_i(x_i^\tau)\biggr).
\end{aligned}
\end{equation}
\end{lemma}
\begin{proof}
With $A_v,B_v$ as in the proof of
Lemma~\ref{lem:two-site-resampling}, the definition of $D_z,D_w$
and independence of the random variables at distinct sites give,
since the path lies in $U_h$ during $I_1$ and in $V_h$ during $I_4$,
\begin{align*}
    P\!\Biggl(&
 \biggl(D_z\prod_{i\in I_1}\sigma_i(x_i^\tau)\biggr)
 \biggl(D_w\prod_{i\in I_4}\sigma_i(x_i^\tau)\biggr)
 \prod_{\substack{i\in I_2\cup I_3:\\x_i^\tau\in\{z,w\}}}
 \sigma_i(x_i^\tau)
 \prod_{\substack{i\in I_2\cup I_3:\\x_i^\tau\notin\{z,w\}}}
 \sigma'_i(x_i^\tau)
 \Biggr)
 \\&=P\!\Biggl(
 (P^\perp A_z)B_z(P^\perp A_w)B_w
 \prod_{\substack{i\in I_1\cup I_4:\\x_i^\tau\notin\{z,w\}}}
 \sigma_i(x_i^\tau)
 \prod_{\substack{i\in I_2\cup I_3:\\x_i^\tau\notin\{z,w\}}}
 \sigma'_i(x_i^\tau)
 \Biggr).
\end{align*}
By independence of $(\sigma_i(v),\sigma'_i(v))_{i=0}^n$
at distinct sites $v$, the right-hand side equals
\begin{equation}\label{eq:visit-factorization}
 \prod_{v\in\{z,w\}}P\big((P^\perp A_v)B_v\big)
 P\!\left(
 \prod_{\substack{i\in I_1\cup I_4:\\x_i^\tau\notin\{z,w\}}}
 \sigma_i(x_i^\tau)
 \prod_{\substack{i\in I_2\cup I_3:\\x_i^\tau\notin\{z,w\}}}
 \sigma'_i(x_i^\tau)
 \right).
\end{equation}
For each Glauber point $v\in\{z,w\}$ and time set $J_v\subseteq T_v$,
inclusion--exclusion gives
\begin{equation}\label{eq:visit-inclusion-exclusion}
 \mathbf1_{\{J_v=T_v\}}
 =\prod_{i\in T_v\setminus J_v}(1-1)
 =\sum_{J_v\subseteq F_v\subseteq T_v}
 (-1)^{|F_v\setminus J_v|}.
\end{equation}
By stationarity, the definition of $b_i$ and
\eqref{eq:visit-inclusion-exclusion}, we can write
\eqref{eq:visit-factorization} as
\begin{equation*}
\begin{aligned}
 \sum_{J_z\subseteq T_z}\sum_{J_w\subseteq T_w}&
 \mathbf1_{\{J_z=T_z\}}\mathbf1_{\{J_w=T_w\}} \prod_{v\in\{z,w\}}
 P\!\left(
 \biggl(P^\perp\prod_{i\in J_v\cap(I_1\cup I_4)}
 \sigma_i(0)\biggr)
 \prod_{i\in J_v\cap(I_2\cup I_3)}\sigma_i(0)
 \right)
 \biggl(P\prod_{i=0}^n b_i(x_i^\tau)\biggr)\\
 &=\sum_{J_z\subseteq T_z}\sum_{J_w\subseteq T_w}
 \sum_{J_z\subseteq F_z\subseteq T_z}
 \sum_{J_w\subseteq F_w\subseteq T_w}
 (-1)^{|F_z\setminus J_z|+|F_w\setminus J_w|}\\
 & \ \ \ \ \ \ \times\prod_{v\in\{z,w\}}
 P\!\left(
 \biggl(P^\perp\prod_{i\in J_v\cap(I_1\cup I_4)}
 \sigma_i(0)\biggr)
 \prod_{i\in J_v\cap(I_2\cup I_3)}\sigma_i(0)
 \right)
 \biggl(P\prod_{i=0}^n b_i(x_i^\tau)\biggr).
\end{aligned}
\end{equation*}
Exchanging the order of summation gives the right-hand side
of~\eqref{eq:couplings}.
\end{proof}

To split the paths at the coupling times, we need to determine
which phases necessarily contain such a time.
\begin{lemma}\label{lem:coupling-times}
For each summand on the right-hand side of~\eqref{eq:couplings}
with non-vanishing expectations at both Glauber points,
we have $F_z\subseteq I_1\cup I_3$ and
$F_w\subseteq I_2\cup I_3\cup I_4$.
Moreover, $F_z$ intersects both $I_1$ and $I_3$,
while $F_w$ intersects both $I_4$ and $I_2\cup I_3$.

If $F_w\cap I_2=\varnothing$, the intersection conditions
imply that both $F_z$ and $F_w$ intersect $I_3$.
By disjointness of $F_z$ and $F_w$, there then exist
two consecutive times $a<b$ in the ordered set
$(F_z\cup F_w)\cap I_3$ such that
\begin{equation}\label{eq:coupling-times}
 a\in F_z,\ b\in F_w
 \qquad\text{or}\qquad
 a\in F_w,\ b\in F_z.
\end{equation}
\end{lemma}

\begin{proof}
Since the path lies in $U_h$ during $I_1$ and in $V_h$
during $I_2$ and $I_4$, we have
\begin{equation*}
 F_z\subseteq T_z\subseteq I_1\cup I_3
 \qquad\textnormal{and}\qquad
 F_w\subseteq T_w\subseteq I_2\cup I_3\cup I_4.
\end{equation*}

If $F_z\cap I_1=\varnothing$ or $F_w\cap I_4=\varnothing$,
the product to which $P^\perp$ is applied in the expectation
at $z$ or $w$, respectively, is empty, so the corresponding
expectation vanishes by $P^\perp1=0$.
Likewise, if $F_z\cap I_3=\varnothing$ or
$F_w\cap(I_2\cup I_3)=\varnothing$, the product outside
$P^\perp$ in the corresponding expectation is empty,
and the expectation vanishes by $PP^\perp=0$.

If $F_w\cap I_2=\varnothing$, both $F_z\cap I_3$ and
$F_w\cap I_3$ are nonempty. Since these sets are disjoint,
their ordered union contains two consecutive times $a<b$
belonging to different sets, which gives~\eqref{eq:coupling-times}.
\end{proof}

\subsection{Deterministic Reorganization}
The coupling times determine where we split the paths. To exploit this structure while preserving the cancellations of the kernels, we separate the crossing kernels by Fourier inversion and estimate the intervening path segments as operator products.
\subsubsection{Separation of the Crossing Kernels}\label{sec:crossing-kernels}
To separate the spatial variables of the crossing kernels
while retaining integrable decay in the Fourier variable,
we use $S_h$ as a transition region for a smooth cut-off.
Fix $\zeta\in C_c^\infty(\mathbb R^d)$ with $0\le\zeta\le1$ and
\begin{equation*}
\begin{alignedat}{2}
 \zeta(u)&=1
    &\qquad&\text{for }|u-x_0|\le\rho_h,\\
 \zeta(u)&=0
    &&\text{for }|u-x_0|\ge\rho_h+\lambda/3,\\
 \|\partial^\alpha\zeta\|_{L^\infty(\mathbb R^d)}
    &\le C_d\lambda^{-|\alpha|}
    &&\text{for }|\alpha|\le d+1.
\end{alignedat}
\end{equation*}
For indices $i,j\in\{1,\ldots,d\}$, a Fourier variable
$\ell\in[-r/2,r/2]^d$ and sites $u,v\in\mathbb Z^d$,
define the restricted plane wave 
\begin{equation*}
    \phi_\ell(u)=\mathbf1_{U_h}(u)e^{2\pi\mathrm i\ell\cdot(u-x_0)/r}
\end{equation*}
and
the partial Fourier transform
\begin{equation*}
    \psi_{ij}(\ell,v)=\mathbf1_{V_h}(v)\sum_{u\in\mathbb Z^d}
 \zeta(u)K_{ij}(u,v)e^{-2\pi\mathrm i\ell\cdot(u-x_0)/r}.
\end{equation*}
The following representation allows us to absorb the two
Fourier factors into the path segments on either side of a crossing.

\begin{lemma}\label{lem:crossing-fourier}
For indices $i,j\in\{1,\ldots,d\}$ and sites $u\in U_h$ and $v\in V_h$,
\begin{equation*}
 K_{ij}(u,v)=\frac{1}{r^d}\int_{[-r/2,r/2]^d}
       \phi_\ell(u)\psi_{ij}(\ell,v)\,d\ell.
\end{equation*}
\end{lemma}
\begin{proof}
By the definitions of $\phi_\ell$ and $\psi_{ij}$, we have
\begin{equation*}
\begin{aligned}
\frac{1}{r^d}\int_{[-r/2,r/2]^d}
 \phi_\ell(u)\psi_{ij}(\ell,v)\,d\ell
&=\frac{1}{r^d}\sum_{u'\in\mathbb Z^d}\zeta(u')K_{ij}(u',v)
\int_{[-r/2,r/2]^d}
 e^{2\pi\mathrm i\ell\cdot(u-u')/r}\,d\ell\\
&=\sum_{u'\in\mathbb Z^d}\zeta(u')K_{ij}(u',v)
 \mathbf{1}_{\{u'=u\}}=K_{ij}(u,v),
\end{aligned}
\end{equation*}
where the second equality follows from the orthogonality
of the Fourier characters and the last from
$\zeta=1$ on $U_h$ and $u\in U_h$.
\end{proof}

\subsubsection{Path Segments and an Additional Crossing}\label{sec:path-segments}
Recall that the multipliers $b_i$ defined in Section~\ref{sec:coupling-conditions}
are independent of the Glauber points. We can therefore
express the sums over path segments between crossings and
coupling times as operator products. For times $a<b$ in
the same phase, set
\begin{equation*}
  K_{[a,b]}=b_aK_{a+1}b_{a+1}\ldots b_{b-1}K_b
  \quad\textnormal{and}\quad K_{[a,a]}=I.
\end{equation*}
Since $|b_i|\le1$, it follows from~\eqref{eq:kernel-lp}
that, for each realization of the random variables,
\begin{equation}\label{eq:segment-norms}
\begin{aligned}
 \|K_{[a,b]}\|_{\ell^2\to\ell^2}\le1
 \quad\textnormal{and}\quad
 \|K_{[a,b]}\|_{\ell^p\to\ell^p}\le C_{d,p}^{b-a}
 \qquad\text{for }1<p<\infty.
\end{aligned}
\end{equation}
When $F_w\cap I_2=\varnothing$, we cannot split $I_2$
at a coupling time. By Lemma~\ref{lem:coupling-times},
the path then crosses $S_h$ between two coupling times
in $I_3$ at different Glauber points.
Separating this additional crossing restores the three factors
at each Glauber point and provides the decay needed to compensate
for summing over $I_2$.

\begin{lemma}\label{lem:extra-crossing}
Let $F_z,F_w$ be disjoint time sets satisfying the inclusion
and intersection conditions of Lemma~\ref{lem:coupling-times}
with $F_w\cap I_2=\varnothing$, and let $a<b$ be two
consecutive times in $(F_z\cup F_w)\cap I_3$
satisfying~\eqref{eq:coupling-times}.
For Glauber points $z\in U_h$ and $w\in V_h$ with
$|z-x_0|,|w-x_0|\le k$ and multipliers $b_i$ as in
Section~\ref{sec:coupling-conditions}, we have the following representations.
\begin{subequations}
\setlength{\leftmargini}{1.5em}
\begin{enumerate}
\renewcommand{\labelenumi}{\textit{(\roman{enumi})}}
\item If $a\in F_z$ and $b\in F_w$, then, with
$x_a=z$ and $x_b=w$,
\begin{equation}\label{eq:fourth-outward}
\begin{aligned}
 K_{[a,b]}&(z,w)
\\ &=\frac{b_a(z)}{r^d}\sum_{q=a+1}^b\int_{[-r/2,r/2]^d}\!
 \bigg(\sum_{x_{a+1},\ldots,x_{q-1}\in U_h}
 \phi_\ell(x_{q-1})
 \prod_{m=a+1}^{q-1}\big[K_m(x_{m-1},x_m)b_m(x_m)\big]\bigg)\\
 & \ \ \ \ \ \ \ \ \ \ \ \ \ \ \ \ \ \ \ \ \ \ \times
 \bigg(\sum_{v\in V_h}\psi_{i_{q-1}i_q}(\ell,v)K_{[q,b]}(v,w)\bigg)\,d\ell .
\end{aligned}
\end{equation}
\item If $a\in F_w$ and $b\in F_z$, then, with
$x_a=w$ and $x_b=z$,
\begin{equation}\label{eq:fourth-inward}
\begin{aligned}
 K_{[a,b]}&(w,z)
\\ &=\frac{b_a(w)}{r^d}\sum_{q=a+1}^b\int_{[-r/2,r/2]^d}\!
 \bigg(\sum_{x_{a+1},\ldots,x_{q-1}\in V_h}
 \psi_{i_q i_{q-1}}(\ell,x_{q-1})
 \prod_{m=a+1}^{q-1}\big[K_m(x_{m-1},x_m)b_m(x_m)\big]\bigg)\\
 & \ \ \ \ \ \ \ \ \ \ \ \ \ \ \ \ \ \ \ \ \ \ \times
 \bigg(\sum_{u\in U_h}\phi_\ell(u)K_{[q,b]}(u,z)\bigg)\,d\ell .
\end{aligned}
\end{equation}
\end{enumerate}
\end{subequations}
\end{lemma}

\begin{proof}
Since the multipliers vanish on $S_h$ at intermediate times,
each path segment contributing to the kernel of $K_{[a,b]}$
avoids $S_h$ between its endpoints.
For such paths, the first crossing after time $a$ is singled out by
\begin{equation}\label{eq:first-crossing-partition}
\begin{aligned}
 1&=\sum_{q=a+1}^b
 \biggl(\prod_{m=a+1}^{q-1}\mathbf1_{U_h}(x_m)\biggr)
 \mathbf1_{V_h}(x_q),
 \quad\textnormal{if $x_a=z$ and $x_b=w$,}\\
 1&=\sum_{q=a+1}^b
 \biggl(\prod_{m=a+1}^{q-1}\mathbf1_{V_h}(x_m)\biggr)
 \mathbf1_{U_h}(x_q),
 \quad\textnormal{if $x_a=w$ and $x_b=z$.}
\end{aligned}
\end{equation}
By symmetry of the kernel and Lemma~\ref{lem:crossing-fourier},
we have for indices $i,j\in\{1,\ldots,d\}$
\begin{equation*}
 K_{ji}(v,u)=K_{ij}(u,v)
 =\frac1{r^d}\int_{[-r/2,r/2]^d}\!
 \phi_\ell(u)\psi_{ij}(\ell,v)\,d\ell
 \quad\text{for $u\in U_h$ and $v\in V_h$.}
\end{equation*}
Expanding the kernel of $K_{[a,b]}$ as a sum over the
intermediate sites, inserting the respective identity
in~\eqref{eq:first-crossing-partition}, and applying the Fourier representation
to $K_q(x_{q-1},x_q)$ gives
\eqref{eq:fourth-outward} and~\eqref{eq:fourth-inward}.
\end{proof}
\subsection{Final Reorganization}
\subsubsection{Expansion with Fixed Coupling Times}
In~\eqref{eq:couplings}, the summation over the coupling times
depends on the path through $T_z$ and $T_w$.
We reverse the order of summation so that all paths
in the inner sum can be split at the same coupling times.
Combining this reordering with the separation of the three
crossing kernels gives the following representation.

\Needspace{5\baselineskip}
\begin{lemma}\label{lem:marked-visits}
Write $\boldsymbol\ell=(\ell_1,\ell_2,\ell_3)$. We have
\begin{equation}\label{eq:marked-sum}
\begin{aligned}
 \sum_{\tau\in T_r} f_{X^{(k)}_{E,\boldsymbol j}}(x_0^\tau,x_n^\tau)
 =\frac{1}{r^{3d}}&\int_0^1\!\int_0^1\!\int_{[-r/2,r/2]^{3d}}
 \sum_{F\subseteq\{1,\ldots,n\}\setminus\{j_1,j_3\}}
 \sum_{\substack{F_z,F_w\subseteq\{0,\ldots,n\}:\\ F_z\cap F_w=\varnothing}}\\
 &\quad{}\times\sum_{J_z\subseteq F_z}\sum_{J_w\subseteq F_w}
 (-1)^{|F|+|F_z\setminus J_z|+|F_w\setminus J_w|}\\
 &\quad{}\times\Bigg[
 \sum_{\substack{z\in U_h:\\|z-x_0|\le k}}\sum_{\substack{w\in V_h:\\|w-x_0|\le k}}
 \prod_{v\in\{z,w\}}
 P\!\left(\biggl(P^\perp\prod_{i\in J_v\cap(I_1\cup I_4)}\sigma_i(0)\biggr)
              \prod_{i\in J_v\cap(I_2\cup I_3)}\sigma_i(0)\right)\\
 &\quad{}\times\sum_{\tau\in T_r}
 \sum_{\substack{(x_1,\ldots,x_{n-1})\in X^{(k)}_{E,\boldsymbol j}:\\
 x_i^\tau=z\ \text{for }i\in F_z\\
 x_i^\tau=w\ \text{for }i\in F_w}}
 \biggl(P\prod_{i=0}^n b_i(x_i^\tau)\biggr)
 \prod_{\substack{1\le a\le n:\\a\notin\{j_1,j_2,j_3\}}}K_a(x_{a-1}^\tau,x_a^\tau)\\
 &\quad{}\times\phi_{\ell_1}(x_{j_1-1}^\tau)\,
 \psi_{i_{j_1-1}i_{j_1}}(\ell_1,x_{j_1}^\tau)\psi_{i_{j_2}i_{j_2-1}}(\ell_2,x_{j_2-1}^\tau)\,\\
 &\quad{}\times
 \phi_{\ell_2}(x_{j_2}^\tau)\phi_{\ell_3}(x_{j_3-1}^\tau)\,
 \psi_{i_{j_3-1}i_{j_3}}(\ell_3,x_{j_3}^\tau)
 \Bigg]\,d\boldsymbol\ell\,ds\,dt .
\end{aligned}
\end{equation}
\end{lemma}

\begin{proof}Combining
Lemmas~\ref{lem:four-blocks} and~\ref{lem:two-site-resampling}
with~\eqref{eq:couplings} gives
\begin{equation}\label{eq:probabilistic-expansion}
\begin{aligned}
 &P\sigma(x_0^\tau)P^\perp\sigma(x_1^\tau)\ldots P^\perp\sigma(x_n^\tau)\\
 &=\int_0^1\!\int_0^1
   \sum_{F\subseteq\{1,\ldots,n\}\setminus\{j_1,j_3\}}
   \sum_{\substack{z\in U_h:\\|z-x_0|\le k}}
   \sum_{\substack{w\in V_h:\\|w-x_0|\le k}}\\
 &\qquad{}\times\sum_{F_z\subseteq T_z}\sum_{F_w\subseteq T_w}
   \sum_{J_z\subseteq F_z}\sum_{J_w\subseteq F_w}
   (-1)^{|F|+|F_z\setminus J_z|+|F_w\setminus J_w|}\\
 &\qquad{}\times\prod_{v\in\{z,w\}}
   P\!\left(\biggl(P^\perp\prod_{i\in J_v\cap(I_1\cup I_4)}\sigma_i(0)\biggr)
                \prod_{i\in J_v\cap(I_2\cup I_3)}\sigma_i(0)\right)
   \biggl(P\prod_{i=0}^n b_i(x_i^\tau)\biggr)\,ds\,dt.
\end{aligned}
\end{equation}
Since the crossings at $j_1$ and $j_3$ are outward and
that at $j_2$ is inward, using the symmetry relation for
the crossing kernel $K_{j_2}$ and applying
Lemma~\ref{lem:crossing-fourier}, we obtain
\begin{equation}\label{eq:three-crossing-product}
\begin{aligned}
 K_{j_1}(x_{j_1-1}^\tau,x_{j_1}^\tau)&
 K_{j_2}(x_{j_2-1}^\tau,x_{j_2}^\tau)
 K_{j_3}(x_{j_3-1}^\tau,x_{j_3}^\tau)
 \\&=
 K_{j_1}(x_{j_1-1}^\tau,x_{j_1}^\tau)
 K_{i_{j_2}i_{j_2-1}}(x_{j_2}^\tau,x_{j_2-1}^\tau)
 K_{j_3}(x_{j_3-1}^\tau,x_{j_3}^\tau)
 \\&=\frac{1}{r^{3d}}\int_{[-r/2,r/2]^{3d}}
 \phi_{\ell_1}(x_{j_1-1}^\tau)\,
 \psi_{i_{j_1-1}i_{j_1}}(\ell_1,x_{j_1}^\tau)
 \psi_{i_{j_2}i_{j_2-1}}(\ell_2,x_{j_2-1}^\tau)\,
 \\& \ \ \ \ \ \ \ \ \ \ \ \ \ \ \ \ \ \ \ \ \ \ \ \ \ \ \ \ \ \ \ \ \ \ \ \times
 \phi_{\ell_2}(x_{j_2}^\tau)
 \phi_{\ell_3}(x_{j_3-1}^\tau)\,
 \psi_{i_{j_3-1}i_{j_3}}(\ell_3,x_{j_3}^\tau)\,d\boldsymbol\ell.
\end{aligned}
\end{equation}
Inserting~\eqref{eq:probabilistic-expansion} and~\eqref{eq:three-crossing-product}
into the path sum, we exchange the
finite sums with the integrals. 

For fixed Glauber points $z$ and $w$, the conditions $F_z\subseteq T_z$
and $F_w\subseteq T_w$ impose the coupling conditions
$x_i^\tau=z$ for $i\in F_z$ and $x_i^\tau=w$ for $i\in F_w$,
without excluding visits at any other times. Since $z\ne w$, these conditions
also imply $F_z\cap F_w=\varnothing$. We can therefore
reorder the sums as follows:
\begin{equation*}
\begin{aligned}
 \sum_{\tau\in T_r}
   \sum_{(x_1,\ldots,x_{n-1})\in X^{(k)}_{E,\boldsymbol j}}&
   \sum_{F_z\subseteq T_z}\sum_{F_w\subseteq T_w}
   \sum_{J_z\subseteq F_z}\sum_{J_w\subseteq F_w} 1\\
 &=\sum_{\substack{F_z,F_w\subseteq\{0,\ldots,n\}:\\F_z\cap F_w=\varnothing}}
   \sum_{J_z\subseteq F_z}\sum_{J_w\subseteq F_w}
   \sum_{\tau\in T_r}
   \sum_{\substack{(x_1,\ldots,x_{n-1})\in X^{(k)}_{E,\boldsymbol j}:\\
                     x_i^\tau=z\ \text{for }i\in F_z\\
                     x_i^\tau=w\ \text{for }i\in F_w}} 1.
\end{aligned}
\end{equation*}
Since the signs and the expectations at the Glauber points
depend only on $F,F_z,F_w,J_z,J_w$, they can be factored out
of the sums over $z,w,\tau$ and the paths. This gives
\eqref{eq:marked-sum}.
\end{proof}

\subsubsection{Reduction to an $r^d$ Bound}
Since the three crossing kernels yield the factor $r^{-3d}$
in~\eqref{eq:marked-sum} and we normalize by $|T_r|\ge c_dr^d$,
it suffices to bound the bracketed sum by $C_d^n r^d$ with
integrable decay in the Fourier variables.
\begin{lemma}\label{lem:final-reduction}
If the estimate
\begin{equation}\label{eq:final-bound}
 \left|\text{bracketed sum in~\eqref{eq:marked-sum}}\right|
 \le C_d^n r^d\prod_{a=1}^3(1+|\ell_a|)^{-d-1}
\end{equation}
holds for each choice of cuts $F$ and time sets
$F_z,F_w,J_z$ and $J_w$ in~\eqref{eq:marked-sum} with $F_z,F_w$
satisfying the inclusion and intersection conditions of
Lemma~\ref{lem:coupling-times}, each pair of interpolation
parameters $s,t\in[0,1]$ and each triple of Fourier variables
$\boldsymbol\ell\in[-r/2,r/2]^{3d}$, then
\eqref{eq:one-path-class} holds.
\end{lemma}

\begin{proof}
In~\eqref{eq:marked-sum}, there are $2^{n-2}$ choices for $F$ and $5^{n+1}$ choices for $F_z,F_w,J_z$ and $J_w$. Each non-vanishing bracketed sum in~\eqref{eq:marked-sum}
contains a term with a path satisfying the coupling conditions and a
non-vanishing product of the expectations at the Glauber points.
By Lemma~\ref{lem:coupling-times}, its time sets $F_z,F_w$ therefore
satisfy the required inclusion and intersection conditions.
Applying~\eqref{eq:final-bound} to these bracketed sums, we obtain
\begin{equation*}
\begin{aligned}
 \frac{1}{|T_r|}\left|\sum_{\tau\in T_r}
 f_{X^{(k)}_{E,\boldsymbol j}}(x_0^\tau,x_n^\tau)\right|\le
 \frac{2^{n-2}5^{n+1}C_d^n r^d}{|T_r|\,r^{3d}}
 \left(\int_{\mathbb R^d}
 \frac{d\ell}{(1+|\ell|)^{d+1}}\right)^3\le C_d^n r^{-3d},
\end{aligned}
\end{equation*}
since $|T_r|\ge c_dr^d$ and the integral is bounded by $C_d$,
which gives~\eqref{eq:one-path-class}.
\end{proof}

From now on, fix a choice of cuts $F$, time sets $F_z,F_w,J_z$ and $J_w$,
interpolation parameters $s,t$ and Fourier variables $\boldsymbol\ell$
as in Lemma~\ref{lem:final-reduction}.
The remaining task is to prove~\eqref{eq:final-bound}.

\section{Estimation of the Sum}\label{sec:deterministic}
To prove~\eqref{eq:final-bound}, we first estimate the Fourier
factors of the crossing kernels.
The sum over the common translations of the endpoints
allows us to estimate the product of three functions
at each Glauber point in $\ell^2$, using H\"older's inequality
with exponent six.

\subsection{Norm Bounds for the Fourier Factors}

\begin{lemma}\label{lem:phi-norm}
For each Fourier variable $\ell\in[-r/2,r/2]^d$,
\begin{equation*}
 \|\phi_\ell\|_6\le C_d r^{d/6}.
\end{equation*}
\end{lemma}
\begin{proof}
Since $|\phi_\ell|=\mathbf1_{U_h}$ and $\rho_h\le r/4$, we have $\|\phi_\ell\|_6^6=|U_h|\le C_dr^d$.
\end{proof}

For $\psi_{ij}$, we exploit the smooth cut-off introduced in
Section~\ref{sec:crossing-kernels} to obtain decay in $\ell$ by summation by parts.
In addition to the $\ell^6$ bound, we will need an $\ell^2$ bound
when summing over $I_2$ without a coupling time.

\begin{lemma}\label{lem:crossing-norms}
For indices $i,j\in\{1,\ldots,d\}$, an exponent $p\in\{2,6\}$
and a Fourier variable $\ell\in[-r/2,r/2]^d$,
\begin{equation*}
 \|\psi_{ij}(\ell,\cdot)\|_p
 \le C_d n^{2d+1}r^{d/p}(1+|\ell|)^{-d-1}.
\end{equation*}
\end{lemma}
\begin{proof}
For an index $b\in\{1,\ldots,d\}$ and $m=0,\ldots,d+1$, the Fourier
symbol of $\nabla_b^m K_{ij}$, with differences taken in the
first variable, is smooth away from the origin, and its
derivatives of order $|\alpha|\le d+m+1$ are bounded by
$C_d|\theta|^{m-|\alpha|}$ near the origin.
The dyadic Fourier argument in~\cite[Appendix~A]{KL} thus gives
\begin{equation}\label{eq:kernel-differences}
 |\nabla_b^m K_{ij}(u,v)|
 \le C_d(1+|u-v|)^{-d-m}.
\end{equation}

We now exploit the separation of the support of $\zeta$
from $V_h$. Since $\zeta$ is supported in
$\{|u-x_0|\le\rho_h+\lambda/3\}$ and $\lambda\ge6(d+1)$
by our assumption on $r$, we have
\begin{equation*}
 |u-v|\ge c_d\lambda(1+|v-x_0|/r)
 \quad\textnormal{for $v\in V_h$ and
 $|u-x_0|\le\rho_h+\lambda/3+2(d+1)$.}
\end{equation*}
By the discrete product rule, the derivative bounds on $\zeta$
and~\eqref{eq:kernel-differences},
\begin{equation*}
\begin{aligned}
 \|\nabla_b^m(\zeta K_{ij}(\cdot,v))\|_1
 \le C_d r^d\lambda^{-d-m}(1+|v-x_0|/r)^{-d}
 \le C_d n^{d+m}r^{-m}(1+|v-x_0|/r)^{-d}.
\end{aligned}
\end{equation*}

Choosing $b$ such that $|\ell_b|=\max_{1\le s\le d}|\ell_s|$,
summation by parts gives
\begin{equation*}
 |e^{2\pi\mathrm i\ell_b/r}-1|^m
 |\psi_{ij}(\ell,v)|
 \le \|\nabla_b^m(\zeta K_{ij}(\cdot,v))\|_1.
\end{equation*}
Since $|e^{2\pi\mathrm i\ell_b/r}-1|\ge 4|\ell_b|/r$,
the estimates with $m=0$ and $m=d+1$ yield
\begin{equation*}
 |\psi_{ij}(\ell,v)|
 \le C_d n^{2d+1}(1+|\ell|)^{-d-1}
 (1+|v-x_0|/r)^{-d}.
\end{equation*}
Taking $\ell^p$ norms and using that $\psi_{ij}(\ell,\cdot)$
vanishes outside $V_h$, we obtain
\begin{equation*}
\begin{aligned}
 \|\psi_{ij}(\ell,\cdot)\|_p
 \le C_d n^{2d+1}(1+|\ell|)^{-d-1}
 \left(\sum_{v\in\mathbb Z^d}
 (1+|v-x_0|/r)^{-dp}\right)^{1/p}
 \le C_d n^{2d+1}r^{d/p}(1+|\ell|)^{-d-1},
\end{aligned}
\end{equation*}
as claimed.
\end{proof}

\subsection{Estimates at the Glauber Points}
By Lemma~\ref{lem:coupling-times}, $I_2$ is the only phase
that need not contain a coupling time.
We distinguish the cases $F_w\cap I_2\ne\varnothing$ and
$F_w\cap I_2=\varnothing$.
\subsubsection{Coupling Times in All Four Phases}
If $F_w\cap I_2\ne\varnothing$, we can split each phase
at a coupling time. The three crossings then
give three Fourier factors on either side of $S_h$. Summing over
the path segments connecting the crossings to the coupling times
gives the three functions $h_1,h_2$ and $h_3$ at $z$ and the
three functions $h_4,h_5$ and $h_6$ at $w$
in~\eqref{eq:six-functions}. The two remaining path segments
connect the Glauber points to the translated endpoints, giving
the sum in~\eqref{eq:translated-sum}.

\begin{lemma}\label{lem:marked-second-block}
If $F_w\cap I_2\ne\varnothing$, then~\eqref{eq:final-bound} holds.
\end{lemma}

\begin{proof}
By Lemma~\ref{lem:coupling-times}, we can choose coupling times
\begin{equation*}
 p_1\in F_z\cap I_1,\quad p_2\in F_w\cap I_2,\quad
 p_3\in F_z\cap I_3,\quad p_4\in F_w\cap I_4.
\end{equation*}
To retain only $p_1,\ldots,p_4$ as splitting times,
we impose the remaining coupling conditions by Fourier inversion for $v\in\{z,w\}$
and $i\in F_v\setminus\{p_1,\ldots,p_4\}$:
\begin{equation}\label{eq:coupling-fourier}
 \mathbf1_{\{x_i^\tau=v\}}
 =\int_{\mathbb T^d}e^{\mathrm i\theta_i\cdot x_i^\tau}
 e^{-\mathrm i\theta_i\cdot v}\,\frac{d\theta_i}{(2\pi)^d}.
\end{equation}
Inserting~\eqref{eq:coupling-fourier} and factoring out the two
expectations at the Glauber points, the bracketed sum
in~\eqref{eq:marked-sum} becomes, with $b_i(y)$ replaced by
$b_i(y)e^{\mathrm i\theta_i\cdot y}$ for
$i\in(F_z\cup F_w)\setminus\{p_1,\ldots,p_4\}$,
\begin{equation}\label{eq:fourier-visit-sum}
\begin{aligned}
 &\prod_{v\in\{z,w\}}
 P\!\left(
 \biggl(P^\perp\prod_{i\in J_v\cap(I_1\cup I_4)}
 \sigma_i(0)\biggr)
 \prod_{i\in J_v\cap(I_2\cup I_3)}\sigma_i(0)
 \right)\\
 &\quad\times
 \int_{(\mathbb T^d)^{|F_z|+|F_w|-4}}
 P\Bigg[
 \sum_{\substack{z\in U_h:\\|z-x_0|\le k}}
 \sum_{\substack{w\in V_h:\\|w-x_0|\le k}}
 \prod_{v\in\{z,w\}}
 \prod_{i\in F_v\setminus\{p_1,\ldots,p_4\}}
 e^{-\mathrm i\theta_i\cdot v}\\
 &\quad\times
 \sum_{\tau\in T_r}
 \sum_{\substack{
 (x_1,\ldots,x_{n-1})\in X^{(k)}_{E,\boldsymbol j}:\\
 x_{p_1}^\tau=x_{p_3}^\tau=z\\
 x_{p_2}^\tau=x_{p_4}^\tau=w}}
 \prod_{i=0}^n b_i(x_i^\tau)
 \prod_{\substack{1\le a\le n:\\a\notin\{j_1,j_2,j_3\}}}
 K_a(x_{a-1}^\tau,x_a^\tau)\\
 &\quad\times
 \phi_{\ell_1}(x_{j_1-1}^\tau)
 \psi_{i_{j_1-1}i_{j_1}}(\ell_1,x_{j_1}^\tau)
 \psi_{i_{j_2}i_{j_2-1}}(\ell_2,x_{j_2-1}^\tau)\\
 &\quad\times
 \phi_{\ell_2}(x_{j_2}^\tau)
 \phi_{\ell_3}(x_{j_3-1}^\tau)
 \psi_{i_{j_3-1}i_{j_3}}(\ell_3,x_{j_3}^\tau)
 \Bigg]
 \prod_{i\in(F_z\cup F_w)\setminus\{p_1,\ldots,p_4\}}
 \frac{d\theta_i}{(2\pi)^d}.
\end{aligned}
\end{equation}
Summing over the path segments connecting the crossings
to the coupling times at $p_1,\ldots,p_4$ gives the functions
\begin{equation}\label{eq:six-functions}
\begin{aligned}
 h_1(z)&=
 \mathbf1_{\{z\in U_h,\ |z-x_0|\le k\}}
 \prod_{i\in F_z\setminus\{p_1,p_3\}}
 e^{-\mathrm i\theta_i\cdot z}
 \big(K_{[p_1,j_1-1]}(b_{j_1-1}\phi_{\ell_1})\big)(z),\\
 h_2(z)&=\big(\phi_{\ell_2}K_{[j_2,p_3]}\big)(z),\\
 h_3(z)&=
 \big(K_{[p_3,j_3-1]}(b_{j_3-1}\phi_{\ell_3})\big)(z),\\
 h_4(w)&=
 \mathbf1_{\{w\in V_h,\ |w-x_0|\le k\}}
 \prod_{i\in F_w\setminus\{p_2,p_4\}}
 e^{-\mathrm i\theta_i\cdot w}
 \big(\psi_{i_{j_1-1}i_{j_1}}(\ell_1,\cdot)
 K_{[j_1,p_2]}\big)(w),\\
 h_5(w)&=
 \big(K_{[p_2,j_2-1]}
 (b_{j_2-1}\psi_{i_{j_2}i_{j_2-1}}(\ell_2,\cdot))\big)(w),\\
 h_6(w)&=
 \big(\psi_{i_{j_3-1}i_{j_3}}(\ell_3,\cdot)
 K_{[j_3,p_4]}\big)(w).
\end{aligned}
\end{equation}
For fixed Fourier variables $\theta_i$ and each realization of the random variables,
the sum inside $P$ in~\eqref{eq:fourier-visit-sum} thus equals
\begin{equation}\label{eq:translated-sum}
\begin{aligned}
 \sum_{\tau\in T_r}\sum_{w,z}
 (h_4h_5h_6)(w)&K_{[p_4,n]}(w,x_n^\tau)
 b_n(x_n^\tau)
 K_{[0,p_1]}(x_0^\tau,z)(h_1h_2h_3)(z)\\
 &=\sum_{\tau\in T_r}
 \big((h_4h_5h_6)K_{[p_4,n]}\big)(x_n^\tau)
 b_n(x_n^\tau)
 \big(K_{[0,p_1]}(h_1h_2h_3)\big)(x_0^\tau).
\end{aligned}
\end{equation}
The Fourier phases preserve $|b_i|\le1$.
By H\"older's inequality and~\eqref{eq:segment-norms},
the modulus of~\eqref{eq:translated-sum} is bounded by
\begin{equation}\label{eq:six-factors}
\begin{aligned}
 \|(h_4h_5h_6)K_{[p_4,n]}\|_2\,
 \|K_{[0,p_1]}(h_1h_2h_3)\|_2
 \le\|h_4h_5h_6\|_2\,\|h_1h_2h_3\|_2
 \le\prod_{i=1}^6\|h_i\|_6.
\end{aligned}
\end{equation}
Applying the operator norm bounds in~\eqref{eq:segment-norms}
and Lemmas~\ref{lem:phi-norm} and~\ref{lem:crossing-norms},
we obtain
\begin{equation}\label{eq:six-factor-bound}
\begin{aligned}
 \prod_{i=1}^6\|h_i\|_6
 &\le C_d^n\,\|\phi_{\ell_1}\|_6\|\phi_{\ell_2}\|_6
 \|\phi_{\ell_3}\|_6
 \|\psi_{i_{j_1-1}i_{j_1}}(\ell_1,\cdot)\|_6
 \|\psi_{i_{j_2}i_{j_2-1}}(\ell_2,\cdot)\|_6
 \|\psi_{i_{j_3-1}i_{j_3}}(\ell_3,\cdot)\|_6\\
 &\le C_d^n r^d\prod_{e=1}^3(1+|\ell_e|)^{-d-1}.
\end{aligned}
\end{equation}
By $|\sigma_i|\le1$, H\"older's inequality and the
$L^2(\Omega)$ contraction of $P^\perp$, the product of
the two expectations in~\eqref{eq:fourier-visit-sum}
has modulus at most one.
Since the integrals over the $\theta_i$ are normalized,
applying~\eqref{eq:six-factors} and~\eqref{eq:six-factor-bound}
to~\eqref{eq:fourier-visit-sum} gives~\eqref{eq:final-bound}.
\end{proof}

\subsubsection{Coupling Times in Three Phases}
If $F_w\cap I_2=\varnothing$, summing over the entire phase
$I_2$ incurs an additional volume factor $r^d$.
Separating an additional crossing in $I_3$ by
Lemma~\ref{lem:extra-crossing} compensates for this factor
and again yields three functions at each Glauber point.

\begin{lemma}\label{lem:unmarked-second-block}
If $F_w\cap I_2=\varnothing$, then~\eqref{eq:final-bound} holds.
\end{lemma}

\begin{proof}
By Lemma~\ref{lem:coupling-times}, we can choose coupling times
\begin{equation*}
 p_1\in F_z\cap I_1,\qquad p_4\in F_w\cap I_4,
\end{equation*}
and two consecutive coupling times $a<b$ in
$(F_z\cup F_w)\cap I_3$ satisfying~\eqref{eq:coupling-times}.
To retain only $p_1,a,b$ and $p_4$ as splitting times,
we impose the remaining coupling conditions by Fourier
inversion~\eqref{eq:coupling-fourier} for $v\in\{z,w\}$ and
$i\in F_v\setminus\{p_1,a,b,p_4\}$.
Inserting~\eqref{eq:coupling-fourier} and factoring out the two
expectations at the Glauber points, the bracketed sum
in~\eqref{eq:marked-sum} becomes, with $b_i(y)$ replaced by
$b_i(y)e^{\mathrm i\theta_i\cdot y}$ for
$i\in(F_z\cup F_w)\setminus\{p_1,a,b,p_4\}$,
\begin{equation}\label{eq:unmarked-fourier-visit-sum}
\begin{aligned}
 &\prod_{v\in\{z,w\}}
 P\!\left(
 \biggl(P^\perp\prod_{i\in J_v\cap(I_1\cup I_4)}
 \sigma_i(0)\biggr)
 \prod_{i\in J_v\cap(I_2\cup I_3)}\sigma_i(0)
 \right)\\
 &\quad\times
 \int_{(\mathbb T^d)^{|F_z|+|F_w|-4}}
 P\Bigg[
 \sum_{\substack{z\in U_h:\\|z-x_0|\le k}}
 \sum_{\substack{w\in V_h:\\|w-x_0|\le k}}
 \prod_{v\in\{z,w\}}
 \prod_{i\in F_v\setminus\{p_1,a,b,p_4\}}
 e^{-\mathrm i\theta_i\cdot v}\\
 &\quad\times
 \sum_{\tau\in T_r}
 \sum_{\substack{
 (x_1,\ldots,x_{n-1})\in X^{(k)}_{E,\boldsymbol j}:\\
 x_i^\tau=z\ \text{for }i\in F_z\cap\{p_1,a,b,p_4\}\\
 x_i^\tau=w\ \text{for }i\in F_w\cap\{p_1,a,b,p_4\}}}
 \prod_{i=0}^n b_i(x_i^\tau)
 \prod_{\substack{1\le e\le n:\\e\notin\{j_1,j_2,j_3\}}}
 K_e(x_{e-1}^\tau,x_e^\tau)\\
 &\quad\times
 \phi_{\ell_1}(x_{j_1-1}^\tau)
 \psi_{i_{j_1-1}i_{j_1}}(\ell_1,x_{j_1}^\tau)
 \psi_{i_{j_2}i_{j_2-1}}(\ell_2,x_{j_2-1}^\tau)\\
 &\quad\times
 \phi_{\ell_2}(x_{j_2}^\tau)
 \phi_{\ell_3}(x_{j_3-1}^\tau)
 \psi_{i_{j_3-1}i_{j_3}}(\ell_3,x_{j_3}^\tau)
 \Bigg]
 \prod_{i\in(F_z\cup F_w)\setminus\{p_1,a,b,p_4\}}
 \frac{d\theta_i}{(2\pi)^d}.
\end{aligned}
\end{equation}
Summing over the path segments connecting the first and last
outward crossings to the coupling times at $p_1$ and $p_4$,
respectively, gives the functions
\begin{equation}\label{eq:unmarked-end-functions}
\begin{aligned}
 h_1(z)&=
 \mathbf1_{\{z\in U_h,\ |z-x_0|\le k\}}
 \prod_{i\in F_z\setminus\{p_1,a,b,p_4\}}
 e^{-\mathrm i\theta_i\cdot z}
 \big(K_{[p_1,j_1-1]}(b_{j_1-1}\phi_{\ell_1})\big)(z),\\
 h_6(w)&=
 \mathbf1_{\{w\in V_h,\ |w-x_0|\le k\}}
 \prod_{i\in F_w\setminus\{p_1,a,b,p_4\}}
 e^{-\mathrm i\theta_i\cdot w}
 \big(\psi_{i_{j_3-1}i_{j_3}}(\ell_3,\cdot)
 K_{[j_3,p_4]}\big)(w).
\end{aligned}
\end{equation}
The path segment between the coupling times $a$ and $b$
still couples the two Glauber points. We apply
Lemma~\ref{lem:extra-crossing} to $K_{[a,b]}$.
For each crossing time $q\in\{a+1,\ldots,b\}$ and Fourier
variable $\ell\in[-r/2,r/2]^d$, summing over the path segments
in $I_3$ gives four further functions.

If $a\in F_z$ and $b\in F_w$, then by~\eqref{eq:fourth-outward},
\begin{equation}\label{eq:unmarked-outward-functions}
\begin{aligned}
 h_2(z)&=\big(\phi_{\ell_2}K_{[j_2,a]}\big)(z),\\
 h_3(z)&=
 b_a(z)\sum_{x_{a+1},\ldots,x_{q-1}\in U_h}
 \phi_\ell(x_{q-1})
 \prod_{m=a+1}^{q-1}
 \big[K_m(x_{m-1},x_m)b_m(x_m)\big],\\
 h_4(w)&=
 \big(\psi_{i_{q-1}i_q}(\ell,\cdot)K_{[q,b]}\big)(w),\\
 h_5(w)&=
 \big(K_{[b,j_3-1]}(b_{j_3-1}\phi_{\ell_3})\big)(w),
\end{aligned}
\end{equation}
where $x_a=z$ in the definition of $h_3$.

If $a\in F_w$ and $b\in F_z$, then by~\eqref{eq:fourth-inward},
\begin{equation}\label{eq:unmarked-inward-functions}
\begin{aligned}
 h_2(z)&=
 \big(K_{[b,j_3-1]}(b_{j_3-1}\phi_{\ell_3})\big)(z),\\
 h_3(z)&=\big(\phi_\ell K_{[q,b]}\big)(z),\\
 h_4(w)&=
 b_a(w)\sum_{x_{a+1},\ldots,x_{q-1}\in V_h}
 \psi_{i_qi_{q-1}}(\ell,x_{q-1})
 \prod_{m=a+1}^{q-1}
 \big[K_m(x_{m-1},x_m)b_m(x_m)\big],\\
 h_5(w)&=\big(\phi_{\ell_2}K_{[j_2,a]}\big)(w),
\end{aligned}
\end{equation}
where $x_a=w$ in the definition of $h_4$.

Since $I_2$ contains no coupling time,
the sum over this phase factors out of the sums over $z,w,\tau$.
For fixed Fourier variables $\theta_i$ and each realization of the random variables,
the sum inside $P$ in~\eqref{eq:unmarked-fourier-visit-sum}
thus equals
\begin{equation}\label{eq:unmarked-translated-sum}
\begin{aligned}
 &\frac{1}{r^d}\sum_{q=a+1}^b
 \int_{[-r/2,r/2]^d}
 \Bigg(
 \sum_{u,v}
 \psi_{i_{j_1-1}i_{j_1}}(\ell_1,u)
 K_{[j_1,j_2-1]}(u,v)
 b_{j_2-1}(v)
 \psi_{i_{j_2}i_{j_2-1}}(\ell_2,v)
 \Bigg)\\
 &\quad\times
 \sum_{\tau\in T_r}\sum_{w,z}
 (h_4h_5h_6)(w)
 K_{[p_4,n]}(w,x_n^\tau)
 b_n(x_n^\tau)
 K_{[0,p_1]}(x_0^\tau,z)
 (h_1h_2h_3)(z)\,d\ell\\
 &=\frac{1}{r^d}\sum_{q=a+1}^b
 \int_{[-r/2,r/2]^d}
 \Bigg(
 \sum_{u,v}
 \psi_{i_{j_1-1}i_{j_1}}(\ell_1,u)
 K_{[j_1,j_2-1]}(u,v)
 b_{j_2-1}(v)
 \psi_{i_{j_2}i_{j_2-1}}(\ell_2,v)
 \Bigg)\\
 &\quad\times
 \sum_{\tau\in T_r}
 \big((h_4h_5h_6)K_{[p_4,n]}\big)(x_n^\tau)
 b_n(x_n^\tau)
 \big(K_{[0,p_1]}(h_1h_2h_3)\big)(x_0^\tau)\,d\ell.
\end{aligned}
\end{equation}
By H\"older's inequality,~\eqref{eq:segment-norms} and
Lemma~\ref{lem:crossing-norms}, the sum over $I_2$ is bounded by
\begin{equation}\label{eq:first-excursion-bound}
\begin{aligned}
 \bigg|\sum_{u,v}
 \psi_{i_{j_1-1}i_{j_1}}&(\ell_1,u)
 K_{[j_1,j_2-1]}(u,v)
 b_{j_2-1}(v)
 \psi_{i_{j_2}i_{j_2-1}}(\ell_2,v)\bigg|\\
 &\le
 \|\psi_{i_{j_1-1}i_{j_1}}(\ell_1,\cdot)\|_2
 \|\psi_{i_{j_2}i_{j_2-1}}(\ell_2,\cdot)\|_2\\
 &\le C_dn^{4d+2}(r^{d/2})^2
 (1+|\ell_1|)^{-d-1}(1+|\ell_2|)^{-d-1}.
\end{aligned}
\end{equation}
By~\eqref{eq:six-factors}, the modulus of the sum over $\tau$
in~\eqref{eq:unmarked-translated-sum} is bounded by
\begin{equation*}
\begin{aligned}
 \|(h_4h_5h_6)K_{[p_4,n]}\|_2\,
 \|K_{[0,p_1]}(h_1h_2h_3)\|_2
 \le\|h_4h_5h_6\|_2\,\|h_1h_2h_3\|_2
 \le\prod_{i=1}^6\|h_i\|_6.
\end{aligned}
\end{equation*}
Applying the operator norm bounds in~\eqref{eq:segment-norms},
we obtain
\begin{equation*}
 \|h_3\|_6\|h_4\|_6
 \le C_d^{b-a-1}\|\phi_\ell\|_6
 \max_{i,j\in\{1,\ldots,d\}}\|\psi_{ij}(\ell,\cdot)\|_6.
\end{equation*}
Hence, by Lemmas~\ref{lem:phi-norm}
and~\ref{lem:crossing-norms},
\begin{equation}\label{eq:unmarked-six-factor-bound}
\begin{aligned}
 \prod_{i=1}^6\|h_i\|_6
 &\le C_d^n\,
 \|\phi_{\ell_1}\|_6
 \|\phi_{\ell_2}\|_6
 \|\phi_{\ell_3}\|_6
 \|\psi_{i_{j_3-1}i_{j_3}}(\ell_3,\cdot)\|_6
 \|\phi_\ell\|_6
 \max_{i,j\in\{1,\ldots,d\}}\|\psi_{ij}(\ell,\cdot)\|_6\\
 &\le C_d^n(r^{d/6})^6
 (1+|\ell_3|)^{-d-1}(1+|\ell|)^{-d-1}.
\end{aligned}
\end{equation}
As in the preceding proof, the product of the two
expectations has modulus at most one.
Since the integrals over the $\theta_i$ are normalized,
applying~\eqref{eq:first-excursion-bound},
\eqref{eq:six-factors} and~\eqref{eq:unmarked-six-factor-bound}
to~\eqref{eq:unmarked-translated-sum} and inserting the
resulting bound into~\eqref{eq:unmarked-fourier-visit-sum},
we obtain
\begin{equation*}
\begin{aligned}
 \left|\text{bracketed sum in~\eqref{eq:marked-sum}}\right|
 &\le \frac{C_d^n}{r^d}\sum_{q=a+1}^b
 \int_{[-r/2,r/2]^d}
 (r^{d/2})^2(r^{d/6})^6
 (1+|\ell|)^{-d-1}
 \prod_{e=1}^3(1+|\ell_e|)^{-d-1}\,d\ell\\
 &\le C_d^n(b-a)r^d
 \prod_{e=1}^3(1+|\ell_e|)^{-d-1}
 \int_{\mathbb R^d}\frac{d\ell}{(1+|\ell|)^{d+1}}\\
 &\le C_d^n r^d
 \prod_{e=1}^3(1+|\ell_e|)^{-d-1},
\end{aligned}
\end{equation*}
since both the number $b-a\le n$ of crossing times $q$ and the integral
are absorbed into $C_d^n$, which gives~\eqref{eq:final-bound}.
\end{proof}

Lemmas~\ref{lem:marked-second-block} and~\ref{lem:unmarked-second-block}
establish~\eqref{eq:final-bound}. Tracing the chain of reductions back
through Lemmas~\ref{lem:final-reduction}, \ref{lem:one-path-class}
and~\ref{lem:translation-limit}, we obtain~\eqref{eq:path-endpoint}
and hence, by Proposition~\ref{prop:path-endpoint}, Theorem~\ref{thm:main}.

\begin{appendix}

   \section{Sharpness of the $3d$ endpoint}
As observed in~\cite[Remark~1.2(ii)]{KL}, the $n=3$ term in the
perturbation series suggests that the decay rate $|x|^{-3d}$
is optimal. We confirm this by showing that its contribution
dominates the higher-order terms.
    \begin{proposition}[Sharpness of the $3d$ endpoint decay]\label{prop:endpoint-sharpness}
Under the assumptions of Theorem~\ref{thm:main}, let
$v=\operatorname{Var}(\sigma(0))>0$. There exist $c_d,R_d>0$ such that,
for every $0<\delta<c_d v^2$ and every $x\in\mathbb Z^d$ with $|x|\ge R_d$,
\begin{equation*}
 \|b_0^\delta(x)\|_{\mathrm{op}}
 \ge c_d v^2\delta^4 |x|^{-3d}\,.
\end{equation*}
\end{proposition}
    \begin{proof}
For $x\ne0$, the terms $n=1,2$ in~\eqref{eq:effective-series} vanish,
and the only irreducible path for $n=3$ is $(x,0,x,0)$
\cite[Section~1.3]{KL}. By independence of $X=\sigma(x)$ and $Y=\sigma(0)$,
its probabilistic contribution to the path sum in~\eqref{eq:path-endpoint}
is $\mathbb E[(X-\mathbb E X)X]\,\mathbb E[Y(Y-\mathbb E Y)]=v^2$.
Set $A=K(x,0)\in\mathbb R^{d\times d}$. Since $K(0,x)=A^{\mathsf T}$,
summing~\eqref{eq:path-endpoint} over $n\ge4$ and the intermediate
indices as in the proof of Proposition~\ref{prop:path-endpoint} gives,
uniformly in $x\ne0$ for all sufficiently small $\delta$,
\begin{equation*}
 \big\|b_0^\delta(x)+\delta^4 v^2 AA^{\mathsf T}A\big\|_{\mathrm{op}}
 \le C_d\delta^5(1+|x|)^{-3d}\,.
\end{equation*}

As $|x|\to\infty$, the kernel of $K$ satisfies
\begin{equation*}
 K(x,0)=\frac{|x|^{-d}}{|\mathbb S^{d-1}|}
 \left(I-d\frac{xx^{\mathsf T}}{|x|^2}\right)+O_d(|x|^{-d-1})\,.
\end{equation*}
Indeed, near the origin the Fourier symbol of $K_{ij}$ differs from
$\theta_i\theta_j/|\theta|^2$ by a remainder whose derivatives of order
$k$ are bounded by $C_{d,k}|\theta|^{1-k}$.
The corresponding continuum kernel away from the origin is
$-\partial_i\partial_j\big(|x|^{2-d}/((d-2)|\mathbb S^{d-1}|)\big)$.
After a smooth cut-off near the origin, the dyadic Fourier argument
used in the proof of Lemma~\ref{lem:crossing-norms} gives the stated error.
Hence $\|A\|_{\mathrm{op}}\ge c_d|x|^{-d}$ for $|x|\ge R_d$.
Since $\|AA^{\mathsf T}A\|_{\mathrm{op}}=\|A\|_{\mathrm{op}}^3$,
the claim follows by the reverse triangle inequality for $\delta<c_d v^2$.
\end{proof}
\end{appendix}

	\subsection*{AI Declaration}
	The proof idea for exploiting the path geometry to improve the application of H\"older's inequality in Bourgain's deterministic lemma in combination with Glauber calculus for better bookkeeping came from the authors. AI helped a lot in proposing the shell structure as a sufficient geometric information, for suggesting the averaging trick to exploit translation-invariance, and for suggesting various specific estimates. The final manuscript was mainly written by  the authors who take full responsibility for its entire content.

	\subsection*{Acknowledgments}
	MB gratefully acknowledges the warm hospitality of the mathematical physics group at the
University of T\"ubingen during several short visits and a week-long
stay in May. The research of ML is supported by the Deutsche Forschungsgemeinschaft (DFG, German Research Foundation) through the grants TRR 352 – Project-ID 470903074 and FOR 5413 – Project-ID 465199066, as well as by the European Union through ERC Starting Grant MathQuantProp, Grant Agreement 101163620.\footnote{Views and opinions expressed are however those of the authors only and do not necessarily
		reflect those of the European Union or the European Research Council Executive Agency. Neither
		the European Union nor the granting authority can be held responsible for them.}


\begin{thebibliography}{99}

\bibitem{Bourgain}
J. Bourgain,
\emph{On a homogenization problem},
Journal of Statistical Physics
\textbf{172} (2018), no.~2, 314--320.

\bibitem{CG}
J.G.~Conlon and M.~Dabkowski, \textit{On regularity of averaged Green's functions in homogenization of elliptic PDE} arXiv preprint arXiv:2610.01656 (2026).

\bibitem{CN-Green}
J.~G. Conlon and A. Naddaf,
\emph{Green's functions for elliptic and parabolic equations with random coefficients},
New York Journal of Mathematics
\textbf{6} (2000), 153--225.

\bibitem{CN-homogenization}
J.~G. Conlon and A. Naddaf,
\emph{On homogenization of elliptic equations with random coefficients},
Electronic Journal of Probability
\textbf{5} (2000), no.~9, 1--58.

\bibitem{DeGiorgi}
E. De Giorgi,
\emph{Sulla differenziabilit\`a e l'analiticit\`a delle estremali degli integrali multipli regolari},
Memorie dell'Accademia delle Scienze di Torino. Classe di Scienze Fisiche, Matematiche e Naturali,
ser.~III, \textbf{3} (1957), 25--43.

\bibitem{Duerinckx}
M. Duerinckx,
\emph{On the size of chaos via Glauber calculus in the classical mean-field dynamics},
Communications in Mathematical Physics
\textbf{382} (2021), no.~1, 613--653.

\bibitem{Duerinckx-BS}
M. Duerinckx,
\emph{Non-perturbative approach to the Bourgain–Spencer conjecture in stochastic homogenization},
Journal de Math\'ematiques Pures et Appliqu\'ees
\textbf{176} (2023), 183-225

\bibitem{DGL}
M. Duerinckx, A. Gloria, and M. Lemm,
\emph{A remark on a surprising result by Bourgain in homogenization},
Communications in Partial Differential Equations
\textbf{44} (2019), no.~12, 1345--1357.

\bibitem{DLP}
M. Duerinckx, M. Lemm, and F. Pagano,
\emph{On Bourgain's approach to stochastic homogenization},
Archive for Rational Mechanics and Analysis
\textbf{249} (2025), no.~6, Article~81.

\bibitem{DR}
M. Duerinckx and T. Ried,
\emph{Bourgain's surprising result in stochastic homogenization},
in \emph{Arbeitsgemeinschaft: Quantitative Stochastic Homogenization},
Oberwolfach Report No.~48/2022, 2781--2784.

\bibitem{GNO}
A. Gloria, S. Neukamm, and F. Otto,
\emph{A regularity theory for random elliptic operators},
Milan Journal of Mathematics
\textbf{88} (2020), 99--170.

\bibitem{KellerLemm}
M.~Keller and M.~Lemm, \textit{Asymptotic expansion of the annealed Green's function and its derivatives}, Mathematical Research Letters \textbf{32} (2025), no.\ 1, 269–291

\bibitem{KL}
J. Kim and M. Lemm,
\emph{On the averaged Green's function of an elliptic equation with random coefficients},
Archive for Rational Mechanics and Analysis
\textbf{234} (2019), no.~3, 1121--1166.

\bibitem{Kozlov}
S.~M. Kozlov,
\emph{Averaging of random operators},
Mathematics of the USSR-Sbornik
\textbf{37} (1980), no.~2, 167--180.

\bibitem{LOW}
J.~Lu, F.~Otto, and L.~Wang. \textit{Optimal artificial boundary conditions based on second-order correctors for three dimensional random elliptic media}, Communications in Partial Differential Equations 49.7-8 (2024): 609-670.

\bibitem{Moser}
J. Moser,
\emph{A new proof of de Giorgi's theorem concerning the regularity problem for elliptic differential equations},
Communications on Pure and Applied Mathematics
\textbf{13} (1960), no.~3, 457--468.

\bibitem{Nash}
J. Nash,
\emph{Continuity of solutions of parabolic and elliptic equations},
American Journal of Mathematics
\textbf{80} (1958), no.~4, 931--954.

\bibitem{Otto}
F. Otto,
\emph{Singular Stochastic PDE: More Geometry and Less Combinatorics},
talk at \emph{Advances in Nonlinear Analysis and Nonlinear Waves},
CY Advanced Studies Institute, Neuville-sur-Oise, 24 May 2023.

\bibitem{PapanicolaouVaradhan}
G.~C. Papanicolaou and S.~R.~S. Varadhan,
\emph{Boundary value problems with rapidly oscillating random coefficients},
in \emph{Random Fields, Vol.~II (Esztergom, 1979)},
Colloquia Mathematica Societatis J\'anos Bolyai \textbf{27},
North-Holland, Amsterdam, 1981, 835--873.

\bibitem{Sigal}
I.~M. Sigal,
\emph{Homogenization problem},
unpublished manuscript.

\end{thebibliography}
\end{document}